\documentclass{amsart}

\usepackage[T1]{fontenc}
\usepackage{lmodern}

\usepackage{amssymb}
\usepackage{graphicx,xcolor}
\usepackage{xfrac,xparse}
\usepackage{microtype}
\AtBeginDocument{\begingroup\small\setbox0=\hbox{$0$}\endgroup}
\usepackage{enumitem}
\usepackage[numbers]{natbib}
\usepackage[plain]{algorithm}
\usepackage{placeins}
\usepackage{xurl}
\usepackage[hidelinks,bookmarks=false]{hyperref}
\usepackage[capitalize,noabbrev]{cleveref}

\hypersetup{
  pdfauthor={Gustavo Zambonin, Ricardo Custódio, Lucia Moura, Daniel Panario},
  pdftitle={Ranking and Unranking Lyndon Words by Coefficient Extraction}
}

\makeatletter
\newcommand{\crefcustom}[2]{\csname cref@#1@format\endcsname{#2}{}{}}
\makeatother
\crefname{claim}{Claim}{Claims}
\crefname{problem}{Problem}{Problems}

\NewDocumentCommand{\Alphabet}{m g}{\IfNoValueTF{#2}{\mathcal A_{#1}}{\mathcal A_{#2}^{#1}}}
\newcommand{\Lyndon}[2]{\mathcal L_{#1,#2}}
\newcommand{\Prenecklace}[2]{\mathcal P_{#1,#2}}
\newcommand{\Necklace}[2]{\mathcal N_{#1,#2}}
\newcommand{\Granddaddy}[2]{\mathcal G_{#1,#2}}
\newcommand{\Irred}[2]{\mathcal I_{#1}(#2)}
\newcommand{\blocks}[1]{\mathcal B(#1)}
\NewDocumentCommand{\Field}{m g}{\IfNoValueTF{#2}{\mathbb F_{#1}}{\mathbb F_{#2}^{#1}}}

\newcommand{\rank}[1]{\operatorname{rank}_{#1}}
\newcommand{\unrank}[1]{\operatorname{unrank}_{#1}}
\newcommand{\lyn}{\operatorname{lyn}}
\newcommand{\divs}[1]{\operatorname{div}(#1)}
\newcommand{\rot}[1]{\langle #1\rangle}
\newcommand{\fac}[3]{#1_{#2:#3}}
\newcommand{\Nbar}[1]{\overline N_{#1}}
\newcommand{\iverson}[1]{[\![#1]\!]}
\DeclareTextFontCommand{\code}{\fontseries{m}\ttfamily}

\newcommand{\vw}{\mathsf{w}}
\newcommand{\vu}{\mathsf{u}}
\newcommand{\vv}{\mathsf{v}}
\newcommand{\vy}{\mathsf{y}}
\newcommand{\lex}{\mathrm{lex}}

\newtheorem{theorem}{Theorem}[section]
\newtheorem{lemma}[theorem]{Lemma}
\newtheorem{proposition}[theorem]{Proposition}
\newtheorem{corollary}[theorem]{Corollary}
\theoremstyle{definition}
\newtheorem{definition}[theorem]{Definition}
\newtheorem{remark}[theorem]{Remark}
\newtheorem{example}[theorem]{Example}

\newcounter{subalgorithm}[algorithm]

\crefalias{subalgorithm}{algorithm}
\newcommand{\namedalg}[2]{\ensuremath{#1} (\cref{#2})}

\newlist{algsteps}{enumerate}{3}
\setlist[algsteps,1]{
  label={\arabic*.},
  ref={\arabic*}
}
\setlist[algsteps,2]{
  label={\arabic{algstepsi}\Alph*.},
  ref={\arabic{algstepsi}\Alph*}
}
\setlist[algsteps,3]{
  label={\Alph{algstepsii}\arabic*.},
  ref={\Alph{algstepsii}\arabic*}
}
\newenvironment{subalgbox}[1]
{\refstepcounter{subalgorithm}\noindent
  \textbf{(\alph{subalgorithm})}\enspace #1\par\nobreak}
{\par}

\title{Ranking and Unranking Lyndon Words by Coefficient Extraction}
\author[Gustavo Zambonin]{\href{https://orcid.org/0000-0002-6962-9347}{Gustavo Zambonin}}
\author[Ricardo Custódio]{\href{https://orcid.org/0000-0001-9611-5694}{Ricardo Custódio}}
\address[Gustavo Zambonin and Ricardo Custódio]{Departamento de Informática e Estatística, Universidade Federal
  de Santa Catarina, Florianópolis, SC 88040-900, Brazil}
\author[Lucia Moura]{\href{https://orcid.org/0000-0003-1763-2584}{Lucia Moura}}
\address[Lucia Moura]{School of Electrical Engineering and Computer Science, University
  of Ottawa, Ottawa, ON K1N 6N5, Canada}
\author[Daniel Panario]{\href{https://orcid.org/0000-0003-3551-4063}{Daniel Panario}}
\address[Daniel Panario]{School of Mathematics and Statistics, Carleton University,
  Ottawa, ON K1S 5B6, Canada}

\begin{document}
\raggedbottom

\begin{abstract}
  Combinatorial ranking assigns each object its position in an ordered family.
  We present new algorithms for ranking and unranking Lyndon words, based on
  counting words whose least rotation exceeds a prefix of a necklace. Each such
  count is a coefficient of a rational generating function. For words of length
  $n$ over an alphabet of size $k$, our ranking algorithm uses
  $O(n\lg(nk)\lg n\lg\lg n)$ word-RAM operations. Repeated ranking with reused
  divisor counts gives an unranking algorithm using $O(n^2\lg k\lg(nk)\lg n)$
  word-RAM operations; for fixed $k$, this is $O(n^2\lg^2 n)$. The same methods
  also yield more efficient algorithms for indexing necklaces and the
  lexicographically smallest de Bruijn sequence. A normal-basis correspondence
  gives an induced order for indexing irreducible polynomials without
  discrete logarithms, using root finding for ranking. We implement the
  algorithms for Lyndon words and compare word unranking with existing~methods.
\end{abstract}
\maketitle
\enlargethispage{2pt}

\section{Introduction}
\label{sec:intro}

Combinatorial ranking assigns each object in a finite ordered family its
position in that order; unranking recovers the object from its position. These
maps provide compact representations and a direct way to generate a uniformly
random object: choose a rank uniformly and unrank it~\cite{Kreher:1998}. For a
large family, efficient unranking must locate the requested object without
listing its~predecessors.

A \emph{Lyndon word} is a word that is strictly smaller, in lexicographic
order, than each of its nontrivial rotations. A word of length $n$ is primitive
if its $n$ rotations are distinct. Each primitive rotation class has one Lyndon
word, making these words canonical representatives of cyclic
structures. They
occur in necklace enumeration, the construction of the lexicographically
smallest de Bruijn sequence, and the representation of irreducible polynomials
over finite fields~\cite{Fredricksen:1978, Golomb:1969, Kopparty:2016}. We
study lexicographic ranking and unranking for length-$n$ Lyndon words over $k$
symbols.

A natural unranking procedure chooses the word one symbol at a time. At each
position, it extends the current prefix with a candidate symbol and pads it
with the largest symbol to form a word of length $n$. It counts the Lyndon
words lexicographically at most that word and chooses the smallest candidate
for which the count is at least the requested rank. The challenge
is to compute these~counts~efficiently.

\subsection{Related work}

\citet{Fredricksen:1978} connect necklaces and Lyndon words to the construction
of de Bruijn sequences. \citet*{Kopparty:2016} establish efficient
necklace indexing and polynomial-size circuits for indexing irreducible
polynomials.
\citet*{Kociumaka:2016} rank Lyndon words in $O(n^2\lg k)$ word operations and
unrank them by repeated ranking in $O(n^3\lg^2 k)$ operations.
\citet{Sawada:201703} give a practical ranking algorithm based on direct
counting. We use repeated ranking and compute each rank by coefficient
extraction from a suitable generating function.

Other restrictions on words lead to related counting problems.
\citet{Gabric:202402} gives ranking and unranking algorithms for
bordered and unbordered words;
\citeauthor*{Radoszewski:202604}~\cite{Radoszewski:2025, Radoszewski:202604}
improve these bounds using the structure of word borders. Their
unranking algorithm counts prefix completions directly, avoiding repeated
ranking. Every Lyndon word is unbordered, but not every unbordered word is
Lyndon, so the two problems require different~counts.

\citet{Hartman:201910} study ranking and unranking binary necklaces
and Lyndon words of fixed density. \citet*{Gabric:202603} study
decoding bounded-weight de Bruijn sequences and related universal cycles.
\citet{Gabric:202607} give constant-amortized-time generation in
colexicographic order, a different task from selecting an object by its rank in
lexicographic order.

\subsection{Contributions}

To compute the cumulative Lyndon rank of a word
(\cref{def:cumulative-rank}), earlier ranking algorithms count
the words with some rotation at most that word. We count the complement, the
words whose least rotation exceeds it. For a prefix of a necklace, we use
comparison blocks to express these counts as coefficients of a rational
function (\cref{thm:cyclic-gf}). The method of \citet{Bostan:202101} extracts
them without expanding the whole series.

Our ranking algorithm uses $O(n\lg(nk)\lg n\lg\lg n)$
operations on a word random-access machine (word-RAM)
(\cref{thm:direct-time}). The unranking algorithm uses
$O(n^2\lg k\lg(nk)\lg n)$ operations (\cref{cor:direct-unrank-time}). For a
fixed alphabet, this gives $O(n^2\lg^2 n)$, improving the $O(n^3\lg^2 k)$
word-RAM unranking bound of \citet*{Kociumaka:2016}. The same counts also give
the ranks of necklaces and the cumulative lengths of their Lyndon roots.
This gives more efficient algorithms for indexing necklaces
(\cref{cor:necklace-indexing}) and
the lexicographically smallest de Bruijn sequence
(\cref{cor:debruijn-indexing}).

Additionally, when $k$ is a prime power, we identify the alphabet symbols with
the elements of the finite field with $k$ elements. A normal basis of its
degree-$n$ extension gives a bijection between Lyndon words of length $n$ and
monic irreducible polynomials of degree $n$ over that
field~\cite{Reutenauer:1988}. We also give formal descriptions of ranking and
unranking algorithms for irreducible polynomials
(\cref{alg:polynomial-indexing}). The ranking algorithm avoids discrete
logarithms, but requires finding a root and recovering its normal coordinates
(\cref{lem:normal-basis}). We implement the algorithms for Lyndon words and
compare word unranking with existing methods. In our experiments, our method is
faster and uses less tracked memory for all tested parameter pairs
(\cref{fig:full-unranking}).

\subsection{Structure}

\Cref{sec:rank-formula} derives a coefficient formula for the cumulative Lyndon
rank from the divisor sum in
\cref{sec:root-counts} and the cyclic
counts in \cref{sec:cyclic}. \Cref{sec:ranking}
gives the direct ranking and unranking
algorithms, and \cref{sec:complexity} analyzes their cost.
\Cref{sec:periodweights} ranks and unranks prenecklaces, necklaces, the
factors of the lexicographically smallest de Bruijn sequence and irreducible
polynomials. \Cref{sec:experiments} reports measurements, and
\cref{sec:conclusion} summarizes the results.

\section{Preliminaries}
\label{sec:rank-formula}

\subsection*{Notation}

We use sans-serif letters such as $\mathsf a,\mathsf c,\vw$ for symbols and
words. We write $\vw$ for an arbitrary word, $\vu$ for a Lyndon word, and $\vy$
for a word used for comparison, usually a prefix of a necklace (henceforth a
\emph{prenecklace}; see \cref{def:prenecklace}). We use $\mathsf P$ for a
prefix with symbols $\mathsf P_i$ and $\mathsf c$ for a candidate symbol.
Italic letters denote numerical values, indices and parameters. Italic
uppercase letters $A,B,\ldots$ denote objects such as counts, polynomials and
arrays, and calligraphic letters $\mathcal A,\mathcal B,\ldots$~denote~sets.

Ranks and positions are one-based. We write $[m] = \{1,\ldots,m\}$,
with $[0] = \varnothing$, and $\divs{n}$ for the set of positive divisors of
$n$. The alphabet is $\Alphabet{k} = \{\mathsf 1,\ldots,\mathsf k\}$,
consisting of the integers $1,\ldots,k$ in their natural order. For a word
$\vw$, we write $w_i$ for its $i$-th symbol $\vw_i$ when using it as an
integer. We write $\Alphabet{n}{k}$ for the set of length-$n$ words over
$\Alphabet{k}$. The empty word is $\varepsilon$. For words $\vv$ and $\vw$, we
write $\vv\vw$ for their concatenation. For a word $\vw$, a factor
is a contiguous substring $\vw_{i:j} = \vw_i\cdots\vw_j$, which
is $\varepsilon$ when $i > j$. For
$s = 0,1,\ldots$, we write $\vw^s = \vw\cdots\vw$ ($s$ times), with
$\vw^0 = \varepsilon$. Thus $\mathsf k^s$ is a word, whereas $k^s$ is an
integer. We write $\prec_\lex$ and $\preccurlyeq_\lex$ for lexicographic order
and its nonstrict version. A rotation of a nonempty word $\vw$ has the form
$\vw_{j+1:|\vw|}\vw_{1:j}$, where $0 \leq j < |\vw|$; we denote the least
rotation of $\vw$ by $\rot{\vw}$.

We write $\lg x = \log_2 x$. In asymptotic bounds, we read $\lg x$
as $\max(1,\log_2 x)$. For a statement $P$, the Iverson bracket
$\iverson{P}$ is $1$ if $P$ is true and $0$ otherwise. For a formal power
series $F(z) = \sum_{i \geq 0}F_i z^i$, we write $[z^i]F(z) = F_i$ and let
$F'(z)$ denote its formal derivative. If $F_i$ counts the objects of size $i$,
then $F(z)$ is their \emph{ordinary generating function}. For zero-indexed
sequences $A$ and $B$, we write $A_{a:b} = (A_a,\ldots,A_b)$ and define their
\emph{convolution} by $(A \ast B)_i = \sum_{j=0}^i A_jB_{i-j}$, extending
finite sequences by zeros. If $A$ and $B$ are coefficient sequences, $A \ast B$
gives the coefficients of the product of their generating~functions.

\subsection{Lyndon words and ranking}

\begin{definition}[Ranking and unranking]
  \label[definition]{def:ranking}
  Let $\mathcal X$ be a finite set with a total order $\prec$ and
  $N = |\mathcal X|$. Its \emph{ranking function} is the order-preserving
  bijection $\rank{\mathcal X}:\mathcal X \to [N]$, given by
  \[
    \rank{\mathcal X}(x) = 1 + |\{y \in \mathcal X:y \prec x\}|.
  \]
  The inverse bijection $\unrank{\mathcal X}:[N] \to \mathcal X$ is the
  \emph{unranking~function}.
\end{definition}

\begin{definition}[{Necklaces and prenecklaces~\cite{Cattell:200011}}]
  \label[definition]{def:prenecklace}
  A word $\vw \ne \varepsilon$ is a \emph{necklace} if $\rot{\vw} = \vw$. A
  \emph{prenecklace} is a word that can be extended to a necklace: a word $\vy$
  is a prenecklace if some necklace $\vv$ has prefix $\vv_{1:|\vy|} = \vy$.
\end{definition}

\begin{definition}[{Lyndon words~\cite{Sawada:201703}}]
  \label[definition]{def:lyndon}
  A nonempty word $\vw$ is a \emph{Lyndon word} if it is strictly smaller in
  the lexicographic order than each nontrivial rotation. For $n \geq 1$, the
  set of length-$n$ Lyndon words is
  \[
    \Lyndon{n}{k} =
    \{\vu \in \Alphabet{n}{k}: \vu \prec_\lex \vu_{j+1:n}\vu_{1:j}
    \text{ for all }1 \leq j < n\},
  \]
  and we write $L_{n,k} = |\Lyndon{n}{k}|$ for its cardinality.
\end{definition}

\begin{example}
  \label[example]{ex:words}
  Take $k = 3$, $n = 5$ and $\vy = \mathsf{12123}$, and consider the word
  $\mathsf{12121}$. Their least rotations are
  \begin{align*}
    \rot{\vy}            & = \vy,            \\
    \rot{\mathsf{12121}} & = \mathsf{11212}.
  \end{align*}
  Thus $\vy$ is a necklace, whereas $\mathsf{12121}$ is not. The latter is a
  prenecklace, as a prefix of the necklace $(\mathsf{12})^3$. The other
  rotations of $\vy$ are $\mathsf{21231}$, $\mathsf{12312}$, $\mathsf{23121}$
  and $\mathsf{31212}$. All exceed $\vy$, so $\vy$ is a Lyndon word.

  Since $5$ is prime, repeating a nontrivial rotation visits every
  position, so only constant words have fewer than $5$ distinct rotations.
  Thus the $3^5 = 243$ words form $51$ rotation classes: three singleton
  classes and $48$ classes of $5$ words. The singleton classes contain the
  constant words $\mathsf{11111}$, $\mathsf{22222}$ and $\mathsf{33333}$, which
  are not Lyndon. The least word of each class of $5$ words is
  Lyndon.
\end{example}

Every necklace is a power of a unique Lyndon word, its \emph{root}. If a
length-$n$ necklace has root length $e$, then $e \mid n$ and the necklace has
$e$ distinct rotations. To select a Lyndon word by its rank, we count how many
Lyndon words lie at or before a given word. We extend the ranking function of
\cref{def:ranking} to all length-$n$ words~by~this~count.

\begin{definition}[Cumulative rank]
  \label[definition]{def:cumulative-rank}
  For $\vw \in \Alphabet{n}{k}$, let
  \[
    \rank{\Lyndon{n}{k}}(\vw) = |\{\vu \in \Lyndon{n}{k}:\vu
    \preccurlyeq_\lex \vw\}|.
  \]
\end{definition}
On Lyndon words, this agrees with the ranking function in \cref{def:ranking};
for other words, it is a count that may be zero.

\begin{example}
  \label[example]{ex:cumulative}
  In \cref{ex:words}, the four smallest Lyndon words of length $5$ are
  $\mathsf{11112}$, $\mathsf{11113}$, $\mathsf{11122}$ and $\mathsf{11123}$, so
  $\rank{\Lyndon{n}{k}}(\mathsf{11123}) = 4$. No Lyndon word of length $5$ is
  at most $\mathsf{11111}$, so $\rank{\Lyndon{n}{k}}(\mathsf{11111}) = 0$.
  \Cref{ex:rank} shows that for $\vy = \mathsf{12123}$,
  $\rank{\Lyndon{n}{k}}(\vy) = 20$, so $\vy$ is the $20$th Lyndon word of
  length $5$.
\end{example}

\subsection{Counting by root length}
\label{sec:root-counts}

Following \citet*{Kociumaka:2016}, we count the length-$d$ words by
comparing their least rotations with the length-$d$ prefix of a fixed word.

\begin{definition}[Auxiliary counts]
  \label[definition]{def:td}
  For a word $\vw$ of length at least $d \geq 1$, let
  \begin{align*}
    N_d(\vw) & = \bigl| \{\vv \in \Alphabet{d}{k}: \rot{\vv} \preccurlyeq_\lex
      \fac{\vw}{1}{d}\} \bigr|, \\
    \Nbar{d}(\vw) & = \bigl| \{\vv \in \Alphabet{d}{k}: \rot{\vv} \succ_\lex
      \fac{\vw}{1}{d}\} \bigr|.
  \end{align*}
  Thus $N_d(\vw) + \Nbar{d}(\vw) = k^d$. We also let
  \begin{align*}
    \mathcal R_d(\vw) & = \{\vu \in \Lyndon{d}{k}:\vu \preccurlyeq_\lex
      \vw_{1:d}\}, \\
    \overline{\mathcal R}_d(\vw) & = \{\vu \in \Lyndon{d}{k}:\vu \succ_\lex
      \vw_{1:d}\}.
  \end{align*}
  We write $R_d(\vw) = |\mathcal R_d(\vw)|$ and
  $\overline R_d(\vw) = |\overline{\mathcal R}_d(\vw)|$.\newline
  By \cref{def:cumulative-rank}, ${R_d(\vw)
    = \rank{\Lyndon{d}{k}}(\vw_{1:d})}$.
\end{definition}

\begin{example}
  \label[example]{ex:counts}
  For $\vy = \mathsf{12123}$ of \cref{ex:words}, only the word $\mathsf 1$ of
  length $1$ is at most $\vy_{1:1}$, so $N_1(\vy) = 1$ and $\Nbar{1}(\vy) = 2$.
  The word $\mathsf{31212}$ is counted in $N_5(\vy)$, as its
  least rotation is $\vy$. The word $\mathsf{32121}$ is counted in
  $\Nbar{5}(\vy)$, as its least rotation $\mathsf{12132}$ exceeds $\vy$. The
  only necklace at most $\vy$ with root length $1$ is $\mathsf 1^5$. Since $5$
  is prime, the other necklaces at most $\vy$ are the $20$ Lyndon words of
  \cref{ex:cumulative}, each with $5$ distinct rotations. Thus
  $N_5(\vy) = 101$.
\end{example}

To compute $N_d(\vy)$, we group the words it counts by the Lyndon roots of
their least rotations. The following lemma compares the factors of a
prenecklace with its prefix of the same length.

\begin{lemma}[{\cite[\crefcustom{lemma}{2.2}]{Cattell:200011}}]
  \label[lemma]{lem:overlap}
  For a prenecklace $\vy$ and $1 \le e \le |\vy|$, the prefix $\vy_{1:e}$ is
  the lexicographically least length-$e$ factor of $\vy$.
\end{lemma}

\begin{example}
  \label[example]{ex:overlap}
  For $\vy = \mathsf{12123}$ of \cref{ex:words}, the factor $\mathsf{123}$
  exceeds the prefix $\mathsf{121}$ at the third symbol, where $1 < 3$. Reading
  from left to right, the length-two factors of $\vy$ are
  $(\mathsf{12},\mathsf{21},\mathsf{12},\mathsf{23})$. Each is at least the
  prefix $\vy_{1:2} = \mathsf{12}$. The second and fourth factors exceed this
  prefix at their first symbol, and the other two equal it. The word
  $\mathsf{12112}$ cannot be a prenecklace because its factor $\mathsf{11}$ at
  positions $3$ and $4$ is smaller than its prefix $\mathsf{12}$.
\end{example}

Whether a root contributes to $N_d(\vy)$ depends on its
comparison with the prefix of $\vy$ of the same length.

\begin{corollary}
  \label[corollary]{cor:periodic-prefix}
  Let $\vy$ be a prenecklace, let $1 \le e \le d \le |\vy|$ with
  $e \mid d$, and let $\vw \in \Alphabet{e}{k}$. Then,
  \[
    \vw^{\sfrac{d}{e}} \preccurlyeq_\lex \vy_{1:d}
    \Longleftrightarrow
    \vw \preccurlyeq_\lex \vy_{1:e}.
  \]
\end{corollary}
\begin{proof}
  If $\vw \prec_\lex \vy_{1:e}$, then
  $\vw^{\sfrac{d}{e}} \prec_\lex \vy_{1:d}$, since their first $e$ symbols are
  $\vw$ and $\vy_{1:e}$, respectively. Likewise, if $\vw \succ_\lex \vy_{1:e}$,
  then $\vw^{\sfrac{d}{e}} \succ_\lex \vy_{1:d}$. If $\vw = \vy_{1:e}$, then
  \cref{lem:overlap} gives $\vw \preccurlyeq_\lex \vy_{je+1:(j+1)e}$ for
  $j = 0,\ldots,\sfrac{d}{e} - 1$. Hence
  $(\vy_{1:e})^{\sfrac{d}{e}} \preccurlyeq_\lex \vy_{1:d}$, which yields the
  claim.
\end{proof}

\begin{example}
  \label[example]{ex:corollary-prefix}
  For $\vy = \mathsf{12123}$ of \cref{ex:words}, take $e = 2$ and $d = 4$. We
  compare a length-two word $\vw$ with $\vy_{1:2} = \mathsf{12}$ and its square
  with $\vy_{1:4} = \mathsf{1212}$. For $\vw = \mathsf{11}$ and
  $\vw = \mathsf{13}$, respectively, we have
  \begin{align*}
    \mathsf{11} \prec_\lex \mathsf{12}
      & \quad\text{and}\quad \mathsf{1111} \prec_\lex \mathsf{1212}, \\
    \mathsf{13} \succ_\lex \mathsf{12}
      & \quad\text{and}\quad \mathsf{1313} \succ_\lex \mathsf{1212}.
  \end{align*}
  The word $\mathsf{11}$ is periodic, illustrating that the corollary applies
  beyond Lyndon words. If $\vw = \mathsf{12}$, the consecutive factors
  $\vy_{1:2}$ and $\vy_{3:4}$ both equal $\vw$, so $\vw^2 = \vy_{1:4}$.

  Equality of $\vw$ and $\vy_{1:e}$ can also give a strict inequality between
  the longer words. Take $e = 1$, $d = 5$ and $\vw = \mathsf 1$. The length-one
  factors of $\vy$ are $(\mathsf 1,\mathsf 2,\mathsf 1,\mathsf 2,\mathsf 3)$,
  each at least $\vw$. Although $\vw = \vy_{1:1}$, we have
  \[
    \vw^5 \prec_\lex \vy,
  \]
  since $\vw^5 = \mathsf{11111}$ differs from $\vy$ at the second symbol, where
  $1 < 2$.
\end{example}

\begin{example}
  We count the length-four words whose least rotations have Lyndon roots of
  length two, keeping $\vy = \mathsf{12123}$ from \cref{ex:corollary-prefix}.
  The length-two Lyndon roots and the distinct rotations of their squares are
  \begin{align*}
    \mathsf{12} & : \mathsf{1212}, \mathsf{2121}, \\
    \mathsf{13} & : \mathsf{1313}, \mathsf{3131}, \\
    \mathsf{23} & : \mathsf{2323}, \mathsf{3232}.
  \end{align*}
  The first word of each pair is the least rotation of both. Only $\mathsf{12}$
  is at most $\vy_{1:2} = \mathsf{12}$, so $R_2(\vy) = 1$ and
  $\overline R_2(\vy) = 2$. The first pair contributes two words to $N_4(\vy)$,
  and the other two pairs contribute four to $\Nbar{4}(\vy)$. These are only
  the contributions from roots of length~two.
\end{example}

The final ingredient for a closed-form expression for the rank of a Lyndon word
is Möbius inversion, which separates the rotations counted by $N_d(\vy)$ by
root length when $\vy$ is a~prenecklace.

\begin{definition}[Möbius function]
  \label[definition]{def:mobius}
  Let $n \geq 1$. The Möbius function is defined as
  \[
    \mu(n) = \begin{cases}
               1,      & n = 1, \\
               (-1)^r, & \text{if $n$ is a product of $r \geq 1$ distinct
                 primes}, \\
               0,      & \text{if a prime square divides $n$}.
             \end{cases}
  \]
\end{definition}

\begin{lemma}[{\cite[\crefcustom{problem}{1.3.2}]{Lothaire:1997}}]
  \label[lemma]{lem:mobius-inversion}
  Let $n \geq 1$ and $f,g:\divs{n} \to \mathbb Z$. Then,
  \[
    \forall d \mid n: f(d) = \sum_{e \mid d}g(e)
    \quad\Longleftrightarrow\quad
    \forall e \mid n: g(e) = \sum_{d \mid e}
    \mu\!\left( \dfrac{e}{d} \right)f(d).
  \]
\end{lemma}

The next formula extends the necklace case of
\citet*[\crefcustom{lemma}{13}]{Kociumaka:2016}
to prenecklaces.
\begin{theorem}
  \label{thm:rank}
  For a prenecklace $\vy$ of length $n \geq 1$,
  \begin{equation*}
    \rank{\Lyndon{n}{k}}(\vy) = \dfrac{1}{n}\sum_{d \mid n}\mu\!\left(
      \dfrac{n}{d} \right)N_d(\vy).
  \end{equation*}
\end{theorem}
\begin{proof}
  By \cref{def:td}, for each $d \in [n]$,
  \[
    N_d(\vy) = \bigl| \{\vw \in \Alphabet{d}{k}:\rot{\vw} \preccurlyeq_\lex
    \vy_{1:d}\} \bigr|.
  \]
  Every $\rot{\vw}$ is a power of a unique Lyndon word $\vu$ with $|\vu| = e$
  and $e \mid d$. Since each $\vw$ has a unique $\rot{\vw}$ and each
  $\rot{\vw}$ has a unique Lyndon root $\vu$, we can rewrite $N_d(\vy)$ as a
  sum of the cardinalities of disjoint sets:
  \begin{align*}
    N_d(\vy)
      & = \sum_{e \mid d}\sum_{\vu \in \Lyndon{e}{k}}
        \bigl|\{\vw \in \Alphabet{d}{k}:
        \rot{\vw} = \vu^{\sfrac{d}{e}},\rot{\vw} \preccurlyeq_\lex
        \vy_{1:d}\}\bigr| \\
      & = \sum_{e \mid d}\sum_{\vu \in \mathcal R_e(\vy)}
        \bigl|\{\vw \in \Alphabet{d}{k}:
        \rot{\vw} = \vu^{\sfrac{d}{e}}\}\bigr|.
        \tag*{[\cref{cor:periodic-prefix}]}
  \end{align*}
  Each set in the second sum consists of the $e$ distinct rotations of
  $\vu^{\sfrac{d}{e}}$. Thus,
  \begin{align*}
    N_d(\vy) & = \sum_{e \mid d} \sum_{\vu \in \mathcal R_e(\vy)} e \\
             & = \sum_{e \mid d}eR_e(\vy) \\
             & = \sum_{e \mid d}e\,\rank{\Lyndon{e}{k}}(\vy_{1:e}).
               \tag*{[\cref{def:td}]}
  \end{align*}
  We can now apply the Möbius inversion formula by setting $f(d) = N_d(\vy)$
  and $g(e) = e\rank{\Lyndon{e}{k}}(\vy_{1:e})$:
  \begin{align*}
    e\rank{\Lyndon{e}{k}}(\vy_{1:e})
      & = \sum_{d \mid e}\mu\!\left( \dfrac{e}{d} \right)N_d(\vy)
      \tag*{[\cref{lem:mobius-inversion}]} \\
    \rank{\Lyndon{n}{k}}(\vy)
      & = \dfrac{1}{n}\sum_{d \mid n}\mu\!\left( \dfrac{n}{d} \right)N_d(\vy),
      \tag*{[$e = n$]}
  \end{align*}
  which yields the claim.
\end{proof}

\begin{corollary}[{\cite[\crefcustom{section}{5.1}]{Lothaire:1997}}]
  \label[corollary]{cor:lyndon-count}
  For $n,k \geq 1$, the number of length-$n$ Lyndon words over $k$ symbols is
  given by
  \[
    {L_{n,k}} = \dfrac{1}{n}\sum_{d \mid n}\mu\!\left( \dfrac{n}{d} \right)k^d.
  \]
\end{corollary}
\begin{proof}
  For $\vy = \mathsf k^n$, we have $\rank{\Lyndon{n}{k}}(\vy) = {L_{n,k}}$ and
  $N_d(\vy) = k^d$,\newline
  and \cref{thm:rank} applies.
\end{proof}

\begin{example}
  \label[example]{ex:mobius}
  For $\vy = \mathsf{12123}$ of \cref{ex:words}, the divisors of $5$ are $1$
  and $5$, with $\mu(5) = -1$ and $\mu(1) = 1$. By \cref{thm:rank} and
  \cref{ex:counts},
  \begin{align*}
    5\rank{\Lyndon{n}{k}}(\vy) & = N_5(\vy) - N_1(\vy) \\
              & = {101 - 1},
  \end{align*}
  so the term $N_1(\vy)$ removes the word $\mathsf 1^5$, whose root has length
  $1$. The division by $n = 5$ then counts each Lyndon word once, instead of
  once per rotation. \Cref{ex:rank} computes $\rank{\Lyndon{n}{k}}(\vy)$. For
  $\vy = \mathsf 3^5$, we have ${L_{5,3}} = \sfrac{(3^5 - 3)}{5}$, which is
  $48$; the subtraction removes the three words $\mathsf a^5$ with
  $\mathsf a \in \Alphabet{3}$.
\end{example}

\subsection{Cyclic counts}
\label{sec:cyclic}

To rank a prenecklace $\vy$ of length $n \geq 1$ by \cref{thm:rank}, we need
the counts $N_d(\vy)$ for $d \mid n$. We compute them by counting the
complement $\Nbar{d}(\vy)$, the length-$d$ words whose rotations all exceed
$\vy_{1:d}$. We use comparison blocks, defined next, to record
the first differing symbol of a word that exceeds the corresponding prefix
of $\vy$.

\begin{definition}[Comparison blocks]
  \label[definition]{def:blocks}
  For a word $\vy$, the set of \emph{comparison blocks} is
  \[
    \blocks{\vy} = \{\vy_{1:i-1}\mathsf c: i \in [|\vy|],\ y_i < c \leq k\}.
  \]
  We write $\blocks{\vy}^*$ for their concatenation closure: all finite
  concatenations of \mbox{blocks, including $\varepsilon$}.
\end{definition}

There are $k - y_i$ blocks of length $i$, so their generating function is
$B_\vy(z) = \sum_{i=1}^{|\vy|}(k - y_i)z^i$. A word $\mathsf s$ of length
$m \leq |\vy|$ has a prefix in $\blocks{\vy}$ if and only if
$\mathsf s \succ_\lex \vy_{1:m}$, and this prefix is $\mathsf s_{1:i}$ for the
first position $i$ with $s_i \ne y_i$. Since no word in $\blocks{\vy}$ is a
proper prefix of another, each concatenation has a unique factorization into
blocks~\cite[\crefcustom{proposition}{2.1.9}]{Berstel:2010}. For $t \geq 0$,
$B_\vy(z)^t$ counts
concatenations of $t$ blocks by length. Summing over $t$ gives the generating
function of $\blocks{\vy}^*$,
\begin{align*}
  S_\vy(z) & = \sum_{t \geq 0} B_\vy(z)^t \\
           & = \dfrac{1}{1 - B_\vy(z)}.
\end{align*}

\begin{example}
  \label[example]{ex:blocks}
  For $\vy = \mathsf{12123}$ of \cref{ex:words} and $i = 1,\ldots,5$, the
  blocks of length $i$ are $\mathsf 2$ and $\mathsf 3$; $\mathsf{13}$;
  $\mathsf{122}$ and $\mathsf{123}$; $\mathsf{1213}$; and none, as $y_5 = k$.
  Thus
  \begin{align*}
    \blocks{\vy} & = \{\mathsf 2,\mathsf 3,\mathsf{13},\mathsf{122},
      \mathsf{123},\mathsf{1213}\}, \\
    B_\vy(z) & = 2z + z^2 + 2z^3 + z^4.
  \end{align*}
  Each block records one way to exceed $\vy$ for the first time: for instance,
  the block $\mathsf{13}$ agrees with $\vy$ in its first symbol and exceeds it
  in the second. The word $\mathsf{12132}$ first differs from $\vy$ at position
  $4$, where it has $\mathsf 3$ and $\vy$ has $\mathsf 2$. So it begins with
  the block~$\mathsf{1213}$. In fact,
  $\mathsf{12132} = \mathsf{1213} \cdot \mathsf 2$, where a dot separates
  blocks, so $\mathsf{12132}$ lies~in~$\blocks{\vy}^*$.
\end{example}

We want to account for words $\vw$ such that every rotation of
$\vw = \mathsf b_1\cdots\mathsf b_t \in \blocks{\vy}^*$ exceeds $\vy$.
A rotation that starts with a block
$\mathsf b_j$ has a prefix in $\blocks{\vy}$, so it exceeds~$\vy$. Any other
rotation starts with a proper suffix $\mathsf b_{h+1:|\mathsf b|}$ of a block
$\mathsf b = \mathsf b_j$, where $0 < h < |\mathsf b|$. The next lemma, a form
of the observation of \citet[\crefcustom{lemma}{1}]{Sawada:201703}, shows that
this suffix
exceeds $\vy_{1:|\mathsf b|-h}$, so the rotation also exceeds $\vy$.

\begin{lemma}
  \label[lemma]{lem:suffix-exceeds}
  Let $\vy$ be a prenecklace, $\mathsf b \in \blocks{\vy}$ and
  $0 \leq h < |\mathsf b|$.\newline
  Then ${\mathsf b_{h+1:|\mathsf b|}
    \succ_\lex \vy_{1:|\mathsf b|-h}}$.
\end{lemma}
\begin{proof}
  Let $\mathsf b = \vy_{1:i-1}\mathsf c$ and $m = i - h$. Then
  \begin{align*}
    \mathsf b_{h+1:i} & = \vy_{h+1:i-1}\mathsf c \\
                      & \succ_\lex \vy_{h+1:i} \tag*{[$c > y_i$]} \\
                      & \succcurlyeq_\lex \vy_{1:m},
                    \tag*{[\cref{lem:overlap}]}
  \end{align*}
  where the last step holds because $\vy_{h+1:i}$ has the larger symbol at the
  first mismatch of the two words, if any.
\end{proof}

Hence a nonempty suffix of a block has a prefix in $\blocks{\vy}$, which gives
the \mbox{following closure property}.

\begin{lemma}
  \label[lemma]{lem:block-suffix}
  Let $\vy$ be a prenecklace, $\vw \in \blocks{\vy}^*$ and
  $0 \leq h \leq |\vw|$.\newline
  Then ${\vw_{h+1:|\vw|} \in \blocks{\vy}^*}$.
\end{lemma}
\begin{proof}
  Let $\mathsf b$ be a block. Its empty suffix belongs to $\blocks{\vy}^*$. For
  a nonempty suffix $\mathsf s$ of $\mathsf b$,
  \cref{lem:suffix-exceeds} gives
  $\mathsf s \succ_\lex \vy_{1:|\mathsf s|}$, so
  $\mathsf s = \mathsf b'\mathsf s'$ for some block $\mathsf b'$. The remainder
  $\mathsf s'$ is a shorter suffix of $\mathsf b$. By induction on
  $|\mathsf s|$, it belongs to $\blocks{\vy}^*$, and hence so does~$\mathsf s$.
  Now, $\vw = \mathsf b_1\cdots\mathsf b_t$ for some $t$ and
  blocks $\mathsf b_i \in \blocks{\vy}$, $1 \leq i \leq t$.
  Every nonempty suffix of $\vw$ has the
  form $\mathsf s\mathsf b_{j+1}\cdots\mathsf b_t$, where $\mathsf s$ is a
  suffix of $\mathsf b_j$. Thus it belongs to~$\blocks{\vy}^*$; the empty
  suffix does as well, yielding the claim.
\end{proof}

\begin{example}
  \label[example]{ex:suffixes}
  In \cref{ex:blocks}, the proper suffixes of the block $\mathsf{1213}$ are
  $\mathsf{213} = \mathsf 2 \cdot \mathsf{13}$, $\mathsf{13}$ and $\mathsf 3$,
  and those of $\mathsf{123}$ are $\mathsf{23} = \mathsf 2 \cdot \mathsf 3$ and
  $\mathsf 3$. Each of them exceeds the prefix of $\vy$ of the same length; for
  example, $\mathsf{213} \succ_\lex \mathsf{121}$.
\end{example}

The next lemma characterizes the words whose rotations all exceed $\vy$.

\begin{lemma}
  \label[lemma]{lem:count}
  \label[lemma]{lem:cyclic-blocks}
  Let $\vy$ be a prenecklace of length $n \geq 1$ and
  $\vv \in \Alphabet{n}{k}$. Then $\vv_{j+1:n}\vv_{1:j} \in \blocks{\vy}^*$ for
  some $0 \leq j < n$ if and only if $\rot{\vv} \succ_\lex \vy$.
  If $\rot{\vv} \succ_\lex \vy$, then
  $\rot{\vv} \in \blocks{\vy}^*$.
\end{lemma}
\begin{proof}
  Let $\vw = \vv_{j+1:n}\vv_{1:j}$, and suppose that $\vw \in \blocks{\vy}^*$.
  Every rotation of $\vv$ is $\vw_{h+1:n}\vw_{1:h}$ for some $0 \leq h < n$,
  and its prefix $\vw_{h+1:n}$ lies in $\blocks{\vy}^*$ by
  \cref{lem:block-suffix}. So the rotation has a prefix in $\blocks{\vy}$ and
  exceeds $\vy$; in particular, $\rot{\vv} \succ_\lex \vy$.

  Conversely, let $\rot{\vv} \succ_\lex \vy$ and $\vw = \rot{\vv}$. Write
  $\vw = \mathsf p\mathsf s$, where $\mathsf p$ is the longest prefix of $\vw$
  in $\blocks{\vy}^*$, and suppose for the sake of contradiction
  that $\mathsf s \ne \varepsilon$. The rotation $\mathsf s\mathsf p$ is at
  least $\vw$, which exceeds $\vy$, so
  $\mathsf s\mathsf p$ has a prefix $\mathsf b \in \blocks{\vy}$. If
  $|\mathsf b| \leq |\mathsf s|$, then $\mathsf p\mathsf b$ is a longer prefix
  of $\vw$ in $\blocks{\vy}^*$, which is not possible. Hence
  $|\mathsf b| > |\mathsf s|$, and $\mathsf b = \mathsf s\mathsf p_{1:j}$ with
  $j = |\mathsf b| - |\mathsf s|$.
  Then $\vw$ begins with $\mathsf p_{1:j}$, a proper suffix of $\mathsf b$, and
  \cref{lem:suffix-exceeds} gives $\mathsf p_{1:j} \succ_\lex \vy_{1:j}$. As
  $1 \leq j < |\mathsf b|$, the word $\vy_{1:j}$ is also the
  length-$j$ prefix of $\mathsf b$ and of $\mathsf s\mathsf p$.
  Thus $\vw_{1:j} \succ_\lex (\mathsf s\mathsf p)_{1:j}$, so
  $\vw \succ_\lex \mathsf s\mathsf p$, which contradicts $\vw = \rot{\vv}$.
  We conclude that $\mathsf s = \varepsilon$,
  which implies $\vw = \mathsf p$, and so
  $\vw \in \blocks{\vy}^*$.
\end{proof}

\begin{example}
  \label[example]{ex:rotations}
  In \cref{ex:blocks}, the rotations of $\vv = \mathsf{32121}$ are
  $\mathsf{32121}$, $\mathsf{21213}$, $\mathsf{12132}$, $\mathsf{21321}$ and
  $\mathsf{13212}$. All of them exceed $\vy = \mathsf{12123}$,
  and the least one is
  $\mathsf{12132}$, which factors as $\mathsf{1213} \cdot \mathsf 2$ and lies
  in $\blocks{\vy}^*$. The rotation
  $\mathsf{21213} = \mathsf 2 \cdot \mathsf{1213}$ also lies~in~$\blocks{\vy}^*$. In contrast, the least rotation of $\mathsf{31212}$ is
  $\vy$ itself, which does not begin with a block. So $\mathsf{32121}$ counts
  in $\Nbar{5}(\vy)$, and $\mathsf{31212}$ does not.
\end{example}

By \cref{lem:count}, the words counted by $\Nbar{n}(\vy)$ are the words with a
rotation in~$\blocks{\vy}^*$. The next theorem counts them by the block that
contains their~first~symbol.

\begin{theorem}
  \label{thm:cyclic-gf}
  For a prenecklace $\vy$ of length $n \geq 1$ and $d \in [n]$,
  let $B_\vy(z)$ be the polynomial and $S_\vy(z)$ be the generating
  function defined after \cref{def:blocks}, and let $B_\vy'(z)$ be the
  derivative of $B_\vy(z)$. Then
  \[
    \Nbar{d}(\vy) = [z^d]C_\vy(z),
    \quad\text{where}\quad
    C_\vy(z) = {zB_\vy'(z)S_\vy(z)}.
  \]
\end{theorem}
\begin{proof}
  By \cref{def:td}, $\Nbar{d}(\vy) = \Nbar{d}(\vy_{1:d})$. The polynomials
  $B_\vy(z)$ and $B_{\vy_{1:d}}(z)$ agree through degree $d$, so the same holds
  for $C_\vy(z)$ and $C_{\vy_{1:d}}(z)$. Since $\vy_{1:d}$ is a prenecklace, it
  suffices to prove the claim for $d = n$.

  If $\mathsf s\mathsf t,\mathsf t\mathsf s \in \blocks{\vy}^*$, then
  $\mathsf s,\mathsf t \in \blocks{\vy}^*$ by \cref{lem:block-suffix}:
  $\mathsf s$ is a suffix of $\mathsf t\mathsf s$ and $\mathsf t$ is a suffix
  of $\mathsf s\mathsf t$. Since no block is a prefix of another,
  $\blocks{\vy}$ is the minimal generating set~of~$\blocks{\vy}^*$. Thus
  $\blocks{\vy}$ is a circular
  code~\cite[\crefcustom{proposition}{7.1.1}]{Berstel:2010}. The
  counting formula for circular codes then gives
  \begin{align*}
    \Nbar{n}(\vy)
      & = \bigl|\{\vv \in \Alphabet{n}{k} : \rot{\vv} \succ_\lex \vy\}\bigr|
        \tag*{[\cref{def:td}]} \\
      & = \bigl|\{\vv \in \Alphabet{n}{k} :
        \vv_{j+1:n}\vv_{1:j} \in \blocks{\vy}^*
        \text{ for some } 0 \leq j < n\}\bigr|
        \tag*{[\cref{lem:count}]} \\
      & = [z^n]\dfrac{zB_\vy'(z)}{1 - B_\vy(z)},
        \tag*{\cite[\crefcustom{proposition}{7.3.1}]{Berstel:2010}}
  \end{align*}
  yielding the claim.
\end{proof}

For a length-$n$ necklace $\vy$, the values computed by
\citet[\crefcustom{section}{3.2}]{Sawada:201703} by dynamic programming include
$[z^t]S_\vy(z)$ for $0 \leq t \leq n$.
\citet*[\crefcustom{lemma}{29}]{Kociumaka:2016} compute these values by Newton
iteration. Both then count $N_n(\vy)$ directly, with separate
cases depending on whether the comparison crosses the end of the
word~\cite[\crefcustom{section}{3.1}]{Sawada:201703} or correction
terms~\cite[\crefcustom{lemma}{24}]{Kociumaka:2016}.
The comparison blocks are the words read along first-return
paths to the initial state of the automaton
in~\cite[\crefcustom{lemma}{29}]{Kociumaka:2016}.

We are now ready to assemble the earlier results into a ranking formula for
\emph{prenecklaces}, which we can evaluate by extracting one coefficient of the
single rational function $C_\vy(z)$ for each divisor of $n$.

\begin{corollary}
  \label[corollary]{cor:direct-rank}
  For a prenecklace $\vy$ of length $n \geq 1$,
  \[
    \rank{\Lyndon{n}{k}}(\vy) = \dfrac{1}{n}
    \sum_{d \mid n}\mu\!\left( \dfrac{n}{d} \right)
    \bigl( k^d - [z^d]C_\vy(z) \bigr).
  \]
\end{corollary}
\begin{proof}
  For $d \mid n$, \cref{def:td} gives $N_d(\vy) = k^d - \Nbar{d}(\vy)$, and
  \cref{thm:cyclic-gf} expresses $\Nbar{d}(\vy)$ as the coefficient in the
  summand. Substitution into \cref{thm:rank} yields the claim.
\end{proof}

\begin{example}
  \label[example]{ex:rank}
  For $\vy = \mathsf{12123}$ of \cref{ex:blocks}, we have
  \begin{align*}
    B_\vy(z) & = 2z + z^2 + 2z^3 + z^4, \\
    zB_\vy'(z) & = 2z + 2z^2 + 6z^3 + 4z^4,                \\
    S_\vy(z)   & = 1 + 2z + 5z^2 + 14z^3 + 38z^4 + O(z^5).
  \end{align*}
  For example, $[z^2]S_\vy(z) = 5$ counts the block $\mathsf{13}$ and the four
  concatenations of two blocks $\mathsf 2 \cdot \mathsf 2$,
  $\mathsf 2 \cdot \mathsf 3$, $\mathsf 3 \cdot \mathsf 2$ and
  $\mathsf 3 \cdot \mathsf 3$. To extract $[z^5]C_\vy(z)$, we multiply terms of
  $zB_\vy'(z)$ and $S_\vy(z)$ whose exponents add to $5$. For instance, $2z^2$
  and $14z^3$ contribute $2 \cdot 14$. By \cref{thm:cyclic-gf},
  \begin{align*}
    \Nbar{5}(\vy) & \mathrel{=}
      {\sum_{i=1}^{4}\bigl([z^i]zB_\vy'(z)\bigr)
      \bigl([z^{5-i}]S_\vy(z)\bigr)} \\
                       & = 2 \cdot 38 + 2 \cdot 14 + 6 \cdot 5 + 4 \cdot 2 \\
                       & = 142,
  \end{align*}
  and $\Nbar{1}(\vy) = 2$, since $\mathsf 2$ and $\mathsf 3$ exceed $\vy_1$.
  The divisors of $5$ are $1$ and $5$, and \cref{cor:direct-rank} gives
  \begin{align*}
    \rank{\Lyndon{n}{k}}(\vy)
      & = \dfrac{1}{5}\bigl((3^5 - 142) - (3 - 2)\bigr) \\
      & = 20.
  \end{align*}
  Thus $\vy$ is the $20$th of the $48$ Lyndon words of length $5$ over
  $\Alphabet{3}$.
\end{example}

\section{Ranking and unranking}
\label{sec:ranking}

\subsection{Coefficient extraction}

We extract each coefficient $[z^d]C_\vy(z)$ in \cref{cor:direct-rank} with the
method of \citet{Bostan:202101}, without expanding the whole series. If
$H(z) = \sum_{i \ge 0}h_i z^i$, its \emph{even section} is
$H_{\mathrm e}(z) = \sum_{i \ge 0}h_{2i}z^i$ and its \emph{odd section} is
$H_{\mathrm o}(z) = \sum_{i \ge 0}h_{2i+1}z^i$. Thus
$H(z) = H_{\mathrm e}(z^2) + zH_{\mathrm o}(z^2)$.

\begin{proposition}[{\cite[\crefcustom{section}{2.1}]{Bostan:202101}}]
  \label[proposition]{prop:coefficient-reduction}
  For polynomials $A$ and $Q$ with $Q(0) = 1$ and $t \geq 1$, let
  $H(z) = A(z)Q(-z)$ and $V(z^2) = Q(z)Q(-z)$. Then
  \[
    [z^t](A(z)Q(z)^{-1})
      = \begin{cases}
        [z^{\sfrac{t}{2}}](H_{\mathrm e}(z)V(z)^{-1}),
          & \text{if } t \bmod 2 = 0, \\
        [z^{\sfrac{(t-1)}{2}}](H_{\mathrm o}(z)V(z)^{-1}),
          & \text{if } t \bmod 2 \neq 0.
      \end{cases}
  \]
\end{proposition}
\begin{proof}
  We multiply $A(z)Q(z)^{-1}$ by $Q(-z)Q(-z)^{-1}$, which gives
  \begin{align*}
    \dfrac{A(z)}{Q(z)}
      & = \dfrac{A(z)Q(-z)}{Q(z)Q(-z)} \\
      & = \dfrac{H_{\mathrm e}(z^2) + zH_{\mathrm o}(z^2)}{V(z^2)}.
  \end{align*}
  Since $V(z^2)^{-1}$ contains only even powers, for every
  $i \geq 0$ we obtain
  \begin{alignat*}{2}
    \relax[z^{2i}]\dfrac{A(z)}{Q(z)}
      & = [z^{2i}]\dfrac{H_{\mathrm e}(z^2)}{V(z^2)}
      & \qquad\text{and}\qquad
        [z^{2i+1}]\dfrac{A(z)}{Q(z)}
      & = [z^{2i+1}]\dfrac{zH_{\mathrm o}(z^2)}{V(z^2)} \\
      & = [z^i]\dfrac{H_{\mathrm e}(z)}{V(z)}
      && = [z^i]\dfrac{H_{\mathrm o}(z)}{V(z)},
  \end{alignat*}
  which yields the claim.
\end{proof}
The even section $V(z)$ of $Q(z)Q(-z)$ has constant term $Q(0)^2 = 1$. We
retain terms through degree
$\lfloor\sfrac{t}{2}\rfloor$ in both polynomials and repeat until $t = 0$. Then
$[z^0](A(z)Q(z)^{-1}) = A(0)$ because $Q(0) = 1$.

\begin{example}
  \label[example]{ex:reduction-step}
  For $\vy = \mathsf{12123}$ of \cref{ex:words} and $d = 5$,
  \cref{cor:direct-rank} needs $[z^5](A(z)Q(z)^{-1})$, where
  $A(z) = zB_\vy'(z)$ and $Q(z) = 1 - B_\vy(z)$. From $B_\vy(z)$ in
  \cref{ex:blocks}, we obtain $A(z)$ by multiplying the coefficient of
  each $z^i$ by $i$, and $Q(z)$ by subtracting $B_\vy(z)$ from $1$. This gives
  \begin{align*}
    A(z) & = 2z + 2z^2 + 6z^3 + 4z^4,   \\
    Q(z) & = 1 - 2z - z^2 - 2z^3 - z^4,
  \end{align*}
  and $Q(-z) = 1 + 2z - z^2 + 2z^3 - z^4$. Up to degree $5$, the products are
  \begin{align*}
    A(z)Q(-z) & = 2z + 6z^2 + 8z^3 + 18z^4 + 4z^5 + O(z^6), \\
    Q(z)Q(-z) & = 1 - 6z^2 - 9z^4 + O(z^6).
  \end{align*}
  The odd powers in the truncated numerator are
  $2z + 8z^3 + 4z^5 = z(2 + 8z^2 + 4z^4)$, so its odd section is
  $2 + 8z + 4z^2$. As $t = 5$ is odd, we use this section and the even section
  of the denominator to obtain
  \[
    [z^5](A(z)Q(z)^{-1})
      = [z^2]\bigl( (2 + 8z + 4z^2)(1 - 6z - 9z^2)^{-1} \bigr).
  \]
\end{example}

\subsection{Ranking}

In \namedalg{\rank{\Lyndon{n}{k}}}{alg:direct-rank}, we compute the rank of a
length-$n$ prenecklace $\vy$ using \cref{cor:direct-rank}: the Möbius weights
cancel contributions from shorter roots, and division by $n$ accounts for the
$n$ rotations of each length-$n$ Lyndon word counted. We obtain the
complementary counts $\Nbar{d}(\vy)$ in the sum by coefficient extraction using
\cref{prop:coefficient-reduction}. The arrays $A$ and $Q$ initially contain the
coefficients of $zB_\vy'(z)$ and $1 - B_\vy(z)$ up to degree $d$, respectively.
At each reduction, $K_i = (-1)^iQ_i$ gives the coefficients of $Q(-z)$; the
convolutions $A \ast K$ and $Q \ast K$ implement the products in
\cref{prop:coefficient-reduction}. When the target index reaches zero,
$Q_0 = 1$ and $A_0 = \Nbar{d}(\vy)$.

\subsection{Unranking}

In \namedalg{\unrank{\Lyndon{n}{k}}}{alg:direct-unrank}, we construct the
desired length-$n$ Lyndon word $\vu$ from left to right, comparing the
requested rank with the ranks of words that extend the current prefix. At
position $m \in[n]$, we write $\mathsf P = \vu_{1:m-1}$ for the chosen prefix
and $\mathsf c$ for a candidate symbol of value $c$. For $\mathsf P\mathsf c$
to be a prefix of $\vu$, it must be a prenecklace. We call such symbols
\emph{admissible}, although they need not lead to a Lyndon word of length $n$.

To find the admissible symbols, we write $\lyn(\vw)$ for the length of the
longest Lyndon prefix of a nonempty word $\vw$, as
in~\cite[\crefcustom{equation}{9}]{Cattell:200011}.
The next lemma compares $\mathsf c$ with the symbol one period
back. Since $\mathsf P$ has period $s = \lyn(\mathsf P)$,
$\mathsf P_{1:m-s}$ and $\mathsf P_{s+1:m-1}\mathsf c$ agree before their
last symbols, so \cref{lem:overlap} requires $c \geq P_{m-s}$ for~admissibility.

\begin{lemma}[{\cite[\crefcustom{theorem}{2.1}]{Cattell:200011}}]
  \label[lemma]{lem:admissible-extension}
  Let $\mathsf P$ be a prenecklace of length $m - 1$ with $m > 1$, let
  $s = \lyn(\mathsf P)$, and put $f = P_{m-s}$. For a symbol
  $\mathsf c \in \Alphabet{k}$ with value $c$, the word $\mathsf P\mathsf c$
  is a prenecklace if and only if $c \geq f$. If $c \geq f$, then
  \[
    \lyn(\mathsf P\mathsf c) =
    \begin{cases}
      s, & c = f, \\
      m, & c > f.
    \end{cases}
  \]
\end{lemma}

For $m > 1$, the first symbol of $\mathsf P$ is a Lyndon word, so
$1 \leq s \leq m - 1$. In the case $m = 1$, not covered by the
lemma,
$\mathsf P = \varepsilon$, so every symbol is admissible, and we
set $f = 1$ and $s = 1$. Thus $\mathsf k$ is admissible at every position.

\begin{example}
  \label[example]{ex:admissible}
  For the prefix $\mathsf P = \mathsf{121}$ of $\vy = \mathsf{12123}$ in
  \cref{ex:words}, we have $m = 4$ and $\lyn(\mathsf P) = 2$, so $f = P_2$,
  which is $2$. Thus $\mathsf{1211}$ is not a prenecklace: its factor
  $\mathsf{11}$ is smaller than the prefix $\mathsf{12}$. The word
  $\mathsf{1212}$ is a prenecklace with $\lyn(\mathsf{1212}) = 2$, as $c = f$,
  and $\mathsf{1213}$ is a Lyndon word, so $\lyn(\mathsf{1213}) = 4$, as
  $c > f$.
\end{example}

To choose the next symbol, we consider each admissible symbol $\mathsf c$ with
value $c = f,\ldots,k$. The word $\mathsf P\mathsf c\,\mathsf k^{n-m}$ is a
prenecklace and the largest length-$n$ word with prefix $\mathsf P\mathsf c$,
so its cumulative rank counts every Lyndon word with that prefix and with
earlier prefixes. We write
$T_c = n\rank{\Lyndon{n}{k}}(\mathsf P\mathsf c\,\mathsf k^{n-m})$ and
note that, as $c$ increases, the sequence $T_f,\ldots,T_k$ is
nondecreasing. For the requested rank $r$, the next symbol has value
\[
  \min\{c \in \{f,\ldots,k\}: T_c \geq nr\}.
\]
We find it by binary search, evaluating $O(\lg k)$ entries. The target $nr$
stays fixed as the prefix grows. This left-to-right strategy follows
\citet{Sawada:201703}. The next lemma shows that we need not recompute
$\Nbar{d}(\mathsf P)$ for $d < m$ when searching for the next symbol.

\begin{lemma}
  \label[lemma]{lem:fixed-divisor-counts}
  Let $n,k \geq 2$, $m \in[n]$, and
  $\mathcal D = \{d \in \divs{n}:\mu(\sfrac{n}{d}) \ne 0\}$. Let $\vy$ be a
  length-$n$ prenecklace and put $\mathsf P = \vy_{1:m-1}$. Then
  \[
    nL_{n,k} = n\rank{\Lyndon{n}{k}}(\vy)
      + \sum_{\substack{d \in \mathcal D \\ d < m}}
      \mu\!\left( \dfrac{n}{d} \right)\Nbar{d}(\mathsf P)
      + \sum_{\substack{d \in \mathcal D \\ d \geq m}}
      \mu\!\left( \dfrac{n}{d} \right)\Nbar{d}(\vy).
  \]
\end{lemma}
\begin{proof}
  For $d < m$, $\vy$ and $\mathsf P$ have the same first $d$ symbols, so
  $\Nbar{d}(\vy) = \Nbar{d}(\mathsf P)$. Thus
  \begin{align*}
    nL_{n,k} & = \sum_{d \in \mathcal D}\mu\!\left( \dfrac{n}{d} \right)k^d
      \tag*{[\cref{cor:lyndon-count}]} \\
             & = \sum_{d \in \mathcal D}
               \mu\!\left( \dfrac{n}{d} \right)
               \bigl(N_d(\vy) + \Nbar{d}(\vy)\bigr)
               \tag*{[\cref{def:td}]} \\
             & = n\rank{\Lyndon{n}{k}}(\vy)
               + \sum_{d \in \mathcal D}
               \mu\!\left( \dfrac{n}{d} \right)\Nbar{d}(\vy).
               \tag*{[\cref{thm:rank}]}
  \end{align*}
  Splitting the summation at $m$ yields the claim.
\end{proof}

In the pseudocode, $n$ and $k$ are explicit inputs, and the output
follows the delimiter “\code{;}”. For example,
$\rank{\Lyndon{n}{k}}(n,k,\vy;r)$ computes $r = \rank{\Lyndon{n}{k}}(\vy)$.

\begin{algorithm}[tbp]
  \small
  \setlist[algsteps]{nolistsep,leftmargin=1.7em,labelsep=.25em}
  \stepcounter{algorithm}
  \noindent\begin{minipage}[t]{.49\textwidth}
    \raggedright
    \begin{subalgbox}{$\rank{\Lyndon{n}{k}}(n,k,\vy;r)$}
      \label{alg:direct-rank}
      \begin{algsteps}
        \item For $d \in \divs{n}$, set
          $\mu_d \gets \mu(\sfrac{n}{d})$.
        \item Set $\mathcal D \gets \{d \in \divs{n}:
          \mu_d \ne 0\}$.
        \item Set $Z \gets 0$.
        \item For $d \in \mathcal D$ in increasing order:
          \begin{algsteps}
            \item Set
              $(A,Q) \gets ((0)_{i=0}^d,(\iverson{i = 0})_{i=0}^d)$.
            \item For $i = 1,\ldots,d$:
              \begin{algsteps}
                \item Set $A_i \gets i(k - y_i)$.
                \item Set $Q_i \gets y_i - k$.
              \end{algsteps}
            \item Set $t \gets d$.
            \item While $t > 0$:
              \begin{algsteps}
                \item Set $K \gets ((-1)^i Q_i)_{i=0}^t$.
                \item Set
                  $(H,J) \gets ((A \ast K)_{0:t},(Q \ast K)_{0:t})$.
                \item Set
                  $(A,Q) \gets
                    ((H_{2i+(t\bmod 2)})_{i=0}^{\lfloor\sfrac{t}{2}\rfloor},
                    (J_{2i})_{i=0}^{\lfloor\sfrac{t}{2}\rfloor})$.
                \item Set $t \gets \lfloor\sfrac{t}{2}\rfloor$.
              \end{algsteps}
            \item Set $Z \gets Z + \mu_d(k^d - A_0)$.
          \end{algsteps}
        \item Set $r \gets \sfrac{Z}{n}$.
        \item Return $r$.
      \end{algsteps}
    \end{subalgbox}
  \end{minipage}
  \hfill\begin{minipage}[t]{.49\textwidth}
    \raggedright
    \begin{subalgbox}{$\unrank{\Lyndon{n}{k}}(n,k,r;\vu)$}
      \label{alg:direct-unrank}
      \begin{algsteps}
        \item For $d \in \divs{n}$, set
          $\mu_d \gets \mu(\sfrac{n}{d})$.
        \item Set $\mathcal D \gets \{d \in \divs{n}:
          \mu_d \ne 0\}$.
        \item Set $Z \gets nL_{n,k}$.
        \item Set $\mathsf P \gets \varepsilon$.
        \item Set $s \gets 1$.
        \item For $m = 1,\ldots,n$:
          \begin{algsteps}
            \item Set $f \gets 1$.
            \item If $m > 1$, set $f \gets P_{m-s}$.
            \item Set $a \gets f$.
            \item Set $b \gets k$.
            \item While $a < b$:
              \begin{algsteps}
                \item Set $c \gets \lfloor\sfrac{(a+b)}{2}\rfloor$.
                \item Set
                  $T_c \gets Z -
                    \sum_{\substack{d \in \mathcal D \\ d \geq m}} \mu_d
                      \Nbar{d}(\mathsf P\mathsf c\,\mathsf k^{n-m})$.
                \item If $T_c \geq nr$, set $b \gets c$.
                \item If $T_c < nr$, set
                  $a \gets c + 1$.
              \end{algsteps}
            \item Set $\mathsf P \gets \mathsf P\mathsf a$.
            \item If $a > f$, set
              $s \gets m$.
            \item If $m \in \mathcal D$, set
              $Z \gets Z - \mu_m\Nbar{m}(\mathsf P)$.
          \end{algsteps}
        \item Return $\mathsf P$.
      \end{algsteps}
    \end{subalgbox}
  \end{minipage}
  \addtocounter{algorithm}{-1}
  \caption{Direct ranking and unranking by coefficient extraction.}
  \label{alg:direct-methods}
\end{algorithm}

As the prefix grows, we subtract the terms with $d < m$ in
\cref{lem:fixed-divisor-counts} as soon as they become fixed. For
$\vy = \mathsf P\mathsf c\,\mathsf k^{n-m}$, subtracting the terms with
$d \geq m$ from $Z$ gives $T_c$. We compute each $\Nbar{d}$ as in
steps 4A–4D of \namedalg{\rank{\Lyndon{n}{k}}}{alg:direct-rank}, with the given
word in place of $\vy$.

\begin{example}
  \label[example]{ex:reduction}
  For $\vy = \mathsf{12123}$ in \cref{ex:rank}, $\mathcal D = \{1,5\}$. For
  $d = 1$, one reduction of $A(z) = 2z$ and $Q(z) = 1 - 2z$ gives $A_0 = 2$.
  For $d = 5$, the first step is \cref{ex:reduction-step}, and the loop tests
  give
  \[
    \begin{array}{cll}
      t & A(z)                    & Q(z)                      \\
      5 & 2z + 2z^2 + 6z^3 + 4z^4 & 1 - 2z - z^2 - 2z^3 - z^4 \\
      2 & 2 + 8z + 4z^2           & 1 - 6z - 9z^2             \\
      1 & 2 + 34z                 & 1 - 54z                   \\
      0 & 142                     & 1
    \end{array}
  \]
  In every row, $[z^t](A(z)Q(z)^{-1})$ is $142$, the value of $\Nbar{5}(\vy)$
  in \cref{ex:rank}. Step 4E gives $Z = -(3 - 2) + (3^5 - 142)$, that is,
  $Z = 100$, and step 5 returns $r = 20$.
\end{example}

\subsection{Correctness}

We now verify that the coefficient reductions in
\namedalg{\rank{\Lyndon{n}{k}}}{alg:direct-rank} compute the desired rank.

\begin{theorem}
  \label{thm:direct-correctness}
  For $n,k \geq 2$ and a length-$n$ prenecklace $\vy$,
  \namedalg{\rank{\Lyndon{n}{k}}}{alg:direct-rank} returns
  $\rank{\Lyndon{n}{k}}(\vy)$.
\end{theorem}
\begin{proof}
  For a divisor $d$ processed by
  \namedalg{\rank{\Lyndon{n}{k}}}{alg:direct-rank}, let $A(z)$ and $Q(z)$ be
  the polynomials represented by the current arrays $A$ and $Q$. We prove by
  induction on the number of reductions that, at each loop test, $Q_0 = 1$ and
  \[
    [z^t]\dfrac{A(z)}{Q(z)}
    = [z^d]\dfrac{zB_{\vy_{1:d}}'(z)}{1 - B_{\vy_{1:d}}(z)}.
  \]

  \emph{Base case.} The initialization sets $t = d$, $Q_0 = 1$, and $A(z)$ and
  $Q(z)$ to the numerator and denominator on the right. Thus the invariant
  holds before \mbox{the first reduction}.

  \emph{Inductive step.} Suppose the invariant holds with $t > 0$, and let
  $\widetilde A(z)$ and $\widetilde Q(z)$ denote the polynomials after one
  reduction. We have $\widetilde Q_0 = (Q \ast K)_0$ and
  $(Q \ast K)_0 = Q_0^2$, so $\widetilde Q_0 = 1$. Write $p = \mathrm e$ if $t$
  is even and $p = \mathrm o$ otherwise. The algorithm discards product
  coefficients above degree $t$, which do not affect the following extraction:
  \begin{equation*}
    \begin{aligned}[b]
      [z^{\lfloor\sfrac{t}{2}\rfloor}]\dfrac{\widetilde A(z)}{\widetilde Q(z)}
        & = [z^{\lfloor\sfrac{t}{2}\rfloor}]
          \dfrac{(A(z)Q(-z))_p}{(Q(z)Q(-z))_{\mathrm e}} \\
      & = [z^t]\dfrac{A(z)}{Q(z)}.
    \end{aligned}
    \tag*{[\cref{prop:coefficient-reduction}]}
  \end{equation*}
  Updating $t$ to $\lfloor\sfrac{t}{2}\rfloor$ therefore preserves the
  invariant. The loop terminates at $t = 0$, where $A_0$ is the coefficient
  required for $d$, and $k^d - A_0 = N_d(\vy)$ by \cref{def:td,thm:cyclic-gf},
  as $B_{\vy_{1:d}}(z)$ and $B_\vy(z)$ agree up to degree $d$. The accumulated
  value satisfies
  \begin{equation*}
    \begin{aligned}[b]
      Z & = \textstyle\sum_{d \in \mathcal D}
        \mu\!\left( \dfrac{n}{d} \right)N_d(\vy) \\
        & = n\rank{\Lyndon{n}{k}}(\vy).
    \end{aligned}
    \tag*{[\cref{thm:rank}]}
  \end{equation*}
  Hence \namedalg{\rank{\Lyndon{n}{k}}}{alg:direct-rank} returns
  $\rank{\Lyndon{n}{k}}(\vy)$.
\end{proof}

The following corollary shows that
\namedalg{\unrank{\Lyndon{n}{k}}}{alg:direct-unrank} selects the requested word
one symbol at a time.

\begin{corollary}
  \label[corollary]{cor:direct-unrank-correctness}
  For $n,k \geq 2$ and $r \in[{L_{n,k}}]$,
  \namedalg{\unrank{\Lyndon{n}{k}}}{alg:direct-unrank} returns the length-$n$
  Lyndon word of rank $r$.
\end{corollary}
\begin{proof}
  Let $\vu$ be the Lyndon word of rank $r$. We prove by induction on $m$ that,
  at the start of position $m$, the algorithm has chosen
  $\mathsf P = \vu_{1:m-1}$. Initially, $\mathsf P = \varepsilon$. Suppose the
  claim holds at position $m$. For an admissible symbol $\mathsf c$ with value
  $c$, let $\vy = \mathsf P\mathsf c\,\mathsf k^{n-m}$. The word $\vy$ is a
  prenecklace. Step 3 sets $Z = nL_{n,k}$, and step 6H subtracts
  $\mu_m\Nbar{m}(\mathsf P)$ when $m \in \mathcal D$. By \cref{def:td}, each
  subtracted count stays fixed as $\mathsf P$ grows. With the counts computed
  as in the proof of \cref{thm:direct-correctness},
  \cref{lem:fixed-divisor-counts} gives
  $T_c = n\rank{\Lyndon{n}{k}}(\vy)$ in step 6E2. Since $\vu$ has
  prefix $\mathsf P$,
  \[
    \begin{aligned}
      {T_c \geq nr}
        & \quad \Longleftrightarrow \quad \vu \preccurlyeq_\lex \vy \\
        & \quad \Longleftrightarrow \quad {u}_m \leq c.
    \end{aligned}
  \]
  The symbol $\vu_m$ is admissible, and the binary search selects it as the
  smallest symbol satisfying the rank test. The algorithm appends it to
  $\mathsf P$ and updates $s$ by \cref{lem:admissible-extension}, preserving
  the claim. After position $n$, it returns $\vu$.
\end{proof}

\begin{example}
  \label[example]{ex:unrank}
  For $r = 20$, the unranking algorithm recovers $\vu = \mathsf{12123}$ of
  \cref{ex:words}. For each position, the table lists the value $f$ of the
  first admissible symbol, the ranks of the tested words in their search order,
  and the chosen symbol. The algorithm compares these ranks multiplied by $n$
  with $nr = 100$:
  \[
    \begin{array}{cclc}
      m & f & \text{rank tests} & \mathsf u_m \\
      1 & 1 & \rank{\Lyndon{n}{k}}(\mathsf{23333}) = 48 & \mathsf 1 \\
        &   & \rank{\Lyndon{n}{k}}(\mathsf{13333}) = 42 & \\
      2 & 1 & \rank{\Lyndon{n}{k}}(\mathsf{12333}) = 32 & \mathsf 2 \\
        &   & \rank{\Lyndon{n}{k}}(\mathsf{11333}) = 18 & \\
      3 & 1 & \rank{\Lyndon{n}{k}}(\mathsf{12233}) = 27 & \mathsf 1 \\
        &   & \rank{\Lyndon{n}{k}}(\mathsf{12133}) = 22 & \\
      4 & 2 & \rank{\Lyndon{n}{k}}(\mathsf{12123}) = 20 & \mathsf 2 \\
      5 & 1 & \rank{\Lyndon{n}{k}}(\mathsf{12122}) = 19 & \mathsf 3
    \end{array}
  \]
  Initially, $(T_1,T_2,T_3) = (210,240,240)$ and $Z = 240$. At
  $m = 2$, the candidate $\mathsf{11333}$ has rank $18 < 20$, whereas
  $\mathsf{12333}$ has rank $32 \geq 20$, so the second symbol is $\mathsf 2$.
  At $m = 3$, the sequence is $(110,135,160)$. At $m = 4$, we have $f = 2$ and
  $T_2 = 100$, so the next symbol is $\mathsf 2$.
\end{example}

\begin{remark}
  \label[remark]{rem:linear-search}
  We can improve \namedalg{\unrank{\Lyndon{n}{k}}}{alg:direct-unrank} by using
  the degree of $T_c$ as a polynomial in $c$. For
  $\vy = \mathsf P\mathsf c\,\mathsf k^{n-m}$, we have
  $B_\vy(z) = B_{\mathsf P}(z) + (k - c)z^m$, so
  \[
    C_\vy(z) = C_{\mathsf P}(z)
    + (k - c)z^m\bigl( m + C_{\mathsf P}(z) \bigr)S_\vy(z).
  \]
  The first series does not depend on $c$. As
  $S_\vy(z) = \sum_{i \geq 0}(k - c)^iz^{im}S_{\mathsf P}(z)^{i+1}$, the
  coefficient of $z^d$ in the second series is a polynomial in $c$ of degree at
  most $\lfloor\sfrac{d}{m}\rfloor$. Hence $T_c$ is a polynomial in
  $c$ of degree at most $\lfloor\sfrac{n}{m}\rfloor$.

  If $2m > n$, only $d = n$ in \cref{lem:fixed-divisor-counts} varies with $c$,
  and only $i = 0$ contributes to the second series at degree $n$. Since
  \[
    (m + C_{\mathsf P}(z))S_{\mathsf P}(z) =
    mS_{\mathsf P}(z) + zS_{\mathsf P}'(z),
  \]
  we obtain $T_c = T_k - (k - c)h$, where
  $h = n[z^{n-m}]S_{\mathsf P}(z)$. As $\mathsf P$ is a prefix of a Lyndon word
  of length $n \geq 2$, it starts with a symbol smaller than $\mathsf k$, so
  $h > 0$, and the next symbol is
  $\max(f,k - \lfloor\sfrac{(T_k - nr)}{h}\rfloor)$. If
  $2m \leq n < 3m$, $T_c$ is quadratic, so
  $T_k$, $T_{k-1}$ and $T_{k-2}$ determine it when $f \leq k - 2$.

  Our implementation uses both cases. At positions with $2m > n$, it extracts
  the coefficient in $h$ by the reductions of step 4D, starting from
  $A(z) = 1$, $Q(z) = 1 - B_{\mathsf P}(z)$ and $t = n - m$, and selects the
  symbol by the formula above. At positions with $2m \leq n < 3m$ and
  $k - f > 3$, it computes $T_{k-1}$ and $T_{k-2}$ and evaluates the
  resulting quadratic in place of the other rank tests of the binary search.
\end{remark}

We can reduce an arbitrary word $\vw$ to a prenecklace with the same cumulative
rank. The words need not be equal: their ranks agree because no Lyndon word
lies~between~them.

\begin{lemma}
  \label[lemma]{lem:prenecklace-threshold}
  For $n,k \geq 2$ and $\vw \in \Alphabet{n}{k}$, let $\vy$ be the greatest
  length-$n$ prenecklace with $\vy \preccurlyeq_\lex \vw$. Then
  $\rank{\Lyndon{n}{k}}(\vw) = \rank{\Lyndon{n}{k}}(\vy)$.
\end{lemma}
\begin{proof}
  We scan $\vw$ from left to right. We set $f_1 = 1$ and, for $i > 1$, let
  $f_i$ be the value of the first admissible symbol for $\vw_{1:i-1}$ given by
  \cref{lem:admissible-extension}, provided this prefix is a prenecklace. If
  every symbol is admissible, $\vw$ is a prenecklace and we set $\vy = \vw$.
  Otherwise, let $i$ be the first position with ${w}_i < f_i$. Let
  $\vv \in \Alphabet{n}{k}$ be a prenecklace with $\vv \preccurlyeq_\lex \vw$,
  and let $h$ be its first differing position. Since no symbol of value at most
  $w_i$ is admissible at $i$ and $\vv_h$ is admissible, we have $h < i$ and
  $f_h \leq v_h < w_h$. Since $\mathsf 1^n$ is a prenecklace at most $\vw$, we
  let $j < i$ be the greatest position with $w_j > f_j$.

  We set $c = w_j - 1$. Since $c \geq f_j$ and $\mathsf k$ is admissible,
  $\vy = \vw_{1:j-1}\mathsf c\mathsf k^{n-j}$ is a prenecklace by
  \cref{lem:admissible-extension}. As $h \leq j$ (and $v_j \leq c$ if $h = j$),
  \[
    \begin{aligned}
      \vv & \preccurlyeq_\lex \vv_{1:j}\mathsf k^{n-j} \\
          & \preccurlyeq_\lex \vy \\
          & \prec_\lex \vw.
    \end{aligned}
  \]
  Every Lyndon word is a prenecklace, so every Lyndon word at most $\vw$ is at
  most $\vy$ and $\rank{\Lyndon{n}{k}}(\vw) = \rank{\Lyndon{n}{k}}(\vy)$.
\end{proof}

\begin{example}
  \label[example]{ex:threshold}
  The word $\vw = \mathsf{12112}$ of \cref{ex:overlap} is not a prenecklace.
  The scan gives $f_1 = f_2 = f_3 = 1$ and $f_4 = 2$, so $i = 4$, since
  ${w}_4 = 1 < 2$. The greatest earlier position with ${w}_j > f_j$ is $j = 2$,
  so $c = 1$ and $\vy = \mathsf{11333}$. The words $\vw$ and $\vy$ differ, but
  no Lyndon word lies after $\vy$ and at or before $\vw$. Thus,
  \[
    \rank{\Lyndon{n}{k}}(\vw) = 18
    \quad\text{and}\quad
    \rank{\Lyndon{n}{k}}(\vy) = 18.
  \]
\end{example}

\section{Complexity}
\label{sec:complexity}

We analyze the time and space used by the ranking and unranking algorithms in
the word-RAM model. We also consider other algorithms for integer
multiplication. The main cost is multiplying the polynomials in the coefficient
reductions; we implement these products by packing their coefficients into
integers. In this packing, we store each coefficient in its own \emph{field}, a
run of consecutive bits of the integer.

We distinguish operations on integers from operations on machine words; see
also \citet{Sawada:201703} and \citet*{Kociumaka:2016}.

\begin{definition}[Word RAM]
  \label[definition]{def:word-ram}
  In the \emph{word-RAM model}, each machine word has
  $\lambda = \Theta(\lg(n + k))$ bits, with a sufficiently large constant to
  address the polynomial-size memory used by our algorithms. Arithmetic,
  comparison, Boolean operations and shifts on a constant number of words take
  constant time, including multiplication with both halves of the product and
  division with remainder. Array access takes constant time. We measure space
  in machine words; an integer occupying several words is represented and
  processed across those words.
\end{definition}

\citet*{Kociumaka:2016} and \citet{Sawada:201703} state their counts for
necklaces and replace any other word with the greatest necklace below it in
$O(n^2)$ time~\cite[\crefcustom{lemma}{6}]{Kociumaka:2016}. Our counts hold for
every
prenecklace, so a linear-time reduction suffices. In the scan of
\cref{lem:prenecklace-threshold}, updating $f_i$ and keeping the most recent
$j$ take constant time per symbol; writing the resulting prenecklace takes
$O(n)$ word operations and $O(n)$ words. Thus the ranking bounds below also
apply to arbitrary words, allowing comparison with their methods on the same
inputs.

\begin{theorem}
  \label{thm:direct-time}
  For $n,k \geq 2$ and a length-$n$ prenecklace $\vy$,
  \namedalg{\rank{\Lyndon{n}{k}}}{alg:direct-rank} computes its cumulative rank
  in $O(n\lg(nk)\lg n\lg\lg n)$ word operations in~the~\mbox{word-RAM}~model.
\end{theorem}
\begin{proof}
  Steps 1–3 take $O(n\lg n)$ word operations, including a sieve to compute the
  Möbius values at the divisors of $n$. We store and scan $\mathcal D$ in
  increasing order in step 4. For each $d \in \mathcal D$, steps 4A–4C
  initialize $A$, $Q$ and $t$ in $O(d)$ operations.

  In step 4D, we write $t_j = \lfloor\sfrac{d}{2^j}\rfloor$ for the target
  index at reduction $j$. We set $b_0 = 1 + \lceil\lg(dk + 1)\rceil$ and
  $b_{j+1} = 2b_j + \lceil\lg(d + 1)\rceil + 1$. By induction, $b_j$ bounds the
  bit length of each coefficient of $A$ and $Q$: each coefficient in step 4D2
  is a sum of at most $d + 1$ products. Since $t_j > 0$ implies $2^j \leq d$,
  \begin{align*}
    b_j          & = O(2^j\lg(dk)),                     \\
    (t_j + 1)b_j & = O\!\left( (d + 2^j)\lg(dk) \right) \\
                 & = O(d\lg(dk)).
  \end{align*}
  For each convolution $X \ast K$ in step 4D2, with $X \in \{A,Q\}$, we split
  $X$ and $K$ into their positive and negative parts and compute four
  nonnegative products. Fields of $b_{j+1}$ bits prevent carries
  between coefficients. We unpack the four products and combine their
  coefficients with the appropriate signs. By the bound above, packing
  $t_j + 1$ coefficients requires $O(d\lg(dk))$ bits, so we pad each operand to
  $N = \Theta(d\lg(dk))$ bits.

  The first Schönhage–Strassen algorithm multiplies two $N$-bit integers in
  $O(N)$ operations on a RAM with $O(\lg N)$-bit registers and constant-time
  arithmetic, Boolean and shift
  operations~\cite[\crefcustom{theorem}{1(a)}]{Furer:2014}. Since
  $N \leq (n + k)^{O(1)}$, each register fits in $O(1)$ of our machine words.
  The operations of that RAM, including the bounded input and output
  accesses, can therefore be simulated in $O(1)$ word operations. Each product
  takes $O(d\lg(dk))$ word operations in our model; packing, unpacking and the
  remaining steps fit the same bound. Hence step 4D takes $O(d\lg(dk)\lg(2d))$
  word operations.

  In step 4E, computing $k^d$ by binary exponentiation takes $O(d\lg k\lg(2d))$
  operations using the same multiplication bound. Since we process the divisors
  in increasing order, $|Z| \leq dk^d$ after processing $d$; the accumulation
  therefore fits the cost of step 4E below. Steps 5–6, including the final
  division and return, take $O(n)$ operations. Since $\sfrac{n}{d}$ is
  squarefree for $d \in \mathcal D$, a product over the prime divisors~$p$~of~$n$~gives
  \begin{align*}
    \textstyle\sum_{d \in \mathcal D}d
      & = \textstyle n\prod_{p \mid n}\left( 1 + \dfrac{1}{p} \right) \\
      & \leq \textstyle\sum_{d \mid n}d \\
      & = O(n\lg\lg n)
  \end{align*}
  by \citet{Gronwall:1913}. The total is
  \begin{multline*}
    \textstyle\underbrace{O(n\lg n)}_{\text{1–3, 5–6}}
      + \sum_{d \in \mathcal D}\bigl(\underbrace{O(d)}_{\text{4A–4C}}
      + \underbrace{O(d\lg(dk)\lg(2d))}_{\text{4D}}
      + \underbrace{O(d\lg(dk)\lg(2d))}_{\text{4E}} \bigr) \\
    = O(n\lg(nk)\lg n\lg\lg n).
  \end{multline*}
  Thus the claimed time bound holds.
\end{proof}

Each coefficient reduction halves the number of coefficients and roughly
doubles their bit length, which is why every packed product has $O(d\lg(dk))$
bits. By contrast, the coefficients of $S_\vy(z)$ up to degree $d$
can have $\Theta(d^2\lg k)$ bits in total.
\citet*[\crefcustom{section}{6}]{Kociumaka:2016} compute this whole series by
Newton iteration,
since their correction terms use all of its coefficients.

\begin{corollary}
  \label[corollary]{cor:direct-unrank-time}
  For $n,k \geq 2$ and $r \in [L_{n,k}]$,
  \namedalg{\unrank{\Lyndon{n}{k}}}{alg:direct-unrank}
  takes $O(n^2\lg k\lg(nk)\lg n)$ word operations.
\end{corollary}
\begin{proof}
  Steps 1–3 take $O(n\lg(nk)\lg n\lg\lg n)$ operations by
  \cref{cor:lyndon-count} and the proof of \cref{thm:direct-time}. In step 6,
  each position makes $O(\lg k)$ rank tests using steps 4A–4D of
  \namedalg{\rank{\Lyndon{n}{k}}}{alg:direct-rank}. By
  \cref{lem:fixed-divisor-counts}, step 6E2 evaluates $\Nbar{d}$ only while
  $m \leq d$, at most $O(d\lg k)$ times. By the proof of
  \cref{thm:direct-time}, each evaluation takes $O(d\lg(dk)\lg(2d))$
  operations; adding it takes $O(n)$. Constructing each padded candidate $\vy$
  takes $O(n)$ word operations. Step 6H evaluates $\Nbar{m}$ once if
  $m \in \mathcal D$. The remaining work in steps 4–7 takes $O(n^2\lg k)$
  operations. Writing $d = \sfrac{n}{j}$ gives $\sum_{d \mid n}d = O(n\lg n)$
  and $\sum_{d \mid n}d^2 = O(n^2)$. The total cost is
  \begin{multline*}
    \underbrace{O(n\lg(nk)\lg n\lg\lg n)}_{\text{1–3}}
      + \sum_{d \in \mathcal D}\underbrace{O(d\lg k)\bigl(O(n)
      + O(d\lg(dk)\lg(2d))\bigr)}_{\text{6E2, 6H}} \\
    {}+ \underbrace{O(n^2\lg k)}_{\text{4–7}}
      = O(n^2\lg k\lg(nk)\lg n).
  \end{multline*}
  Thus the claim holds.
\end{proof}

For fixed $k$, ranking takes $O(n\lg^2 n\lg\lg n)$ word operations by
\cref{thm:direct-time}, and unranking takes $O(n^2\lg^2 n)$ by
\cref{cor:direct-unrank-time}. If $n$ is a power of a prime $p$, then
$\mathcal D = \{n,\sfrac{n}{p}\}$ because $\sfrac{n}{d}$ must be squarefree for
$d \in \mathcal D$, and the only squarefree powers of $p$ are $1$ and $p$. Thus
$\sum_{d \in \mathcal D}d \leq \sfrac{3n}{2}$, removing the $\lg\lg n$ factor
from the ranking bound. We next bound the workspace in machine words: the
coefficients of $A$ and $Q$ can occupy several words, so counting their entries
alone does not give~their~storage.

\begin{theorem}
  \label{thm:direct-space}
  For a length-$n$ prenecklace $\vy$ with $n,k \geq 2$,
  \namedalg{\rank{\Lyndon{n}{k}}}{alg:direct-rank} computes
  $\rank{\Lyndon{n}{k}}(\vy)$ using $O(n\lg(nk))$ machine words in the word-RAM
  model.
\end{theorem}
\begin{proof}
  In a reduction with $t_j > 0$, the arrays $K,H,J,A,Q$ and the packed operands
  each have $O(t_j + 1)$ fields. Even at the product width $b_{j+1}$, they use
  $O(d\lg(dk))$ bits by \cref{thm:direct-time}. We recall that a machine word
  has $\lambda$ bits. Hence, rounding each field up costs at most one extra
  word, so the total is $O(d\lg(dk)/\lambda + t_j + 1) = O(d)$ words, since
  $d \leq n$ and $\lg(dk) \leq \lg(nk) \leq 2\lg(n + k)$, which is $O(\lambda)$
  by \cref{def:word-ram}. Each multiplication in step 4D2 uses at most
  $O(d\lg(dk))$ words of workspace, since it takes $O(d\lg(dk))$ operations and
  each operation accesses at most a constant number of words. We reuse this
  workspace for successive products and divisors. The input $\vy$, the stored
  Möbius values, $\mathcal D$, $k^d$, $Z$ and $r$ use at most $O(n\lg(nk))$
  further words, so the claim holds.
\end{proof}

\begin{corollary}
  \label[corollary]{cor:direct-unrank-space}
  For $n,k \geq 2$ and $r \in[{L_{n,k}}]$,
  \namedalg{\unrank{\Lyndon{n}{k}}}{alg:direct-unrank} uses $O(n\lg(nk))$
  machine words.
\end{corollary}
\begin{proof}
  The words $\mathsf P$, $\vy$ and $\vu$ occupy $O(n)$ machine words. Both $r$
  and $nr$ are at most $nk^n$, so they also occupy $O(n)$ machine words. Since
  $Z$ starts at $nL_{n,k}$ and at most $n$ counts of size at most $k^n$ are
  added or subtracted, the partial sums over $d$ and the values of $Z$ and
  $T_c$ have magnitude at most $2nk^n$ and likewise occupy $O(n)$
  machine words; only the current $T_c$ is stored. By
  \cref{lem:fixed-divisor-counts}, $Z$ accounts for the contributions with
  $d < m$.
  \namedalg{\unrank{\Lyndon{n}{k}}}{alg:direct-unrank} reuses the workspace of
  \namedalg{\rank{\Lyndon{n}{k}}}{alg:direct-rank} for each remaining
  $\Nbar{d}$, computed one at a time using steps 4A–4D. By
  \cref{thm:direct-space}, this workspace uses $O(n\lg(nk))$ machine words;
  with $O(n)$ additional words, the claim follows.
\end{proof}

We can express the bounds in terms of the exponent for integer multiplication
in the word-RAM model.

\begin{theorem}
  \label{thm:power-multiplication-time}
  For $n,k \geq 2$ and a length-$n$ prenecklace $\vy$, suppose two $t$-word
  integers can be multiplied in $O(t^\alpha)$ word operations for a fixed
  $\alpha > 1$, uniformly in the machine-word size. Then
  \namedalg{\rank{\Lyndon{n}{k}}}{alg:direct-rank} computes
  $\rank{\Lyndon{n}{k}}(\vy)$ in $O(n^\alpha\lg n)$ word operations.
\end{theorem}
\begin{proof}
  We round each field in the proof of \cref{thm:direct-time} up to a whole
  number of machine words. For $d \in \mathcal D$ and $t_j > 0$, we have
  $2^j \leq d$ and $\lg(dk) = O(\lambda)$ as in the proof of
  \cref{thm:direct-space}. The number of words in each packed operand is at
  most
  \begin{align*}
    (t_j + 1)\left\lceil \dfrac{b_{j+1}}{\lambda} \right\rceil
      & \leq (t_j + 1)\left( 1 + \dfrac{b_{j+1}}{\lambda} \right) \\
      & = O\left( (t_j + 1)
        \left( 1 + \dfrac{2^j\lg(dk)}{\lambda} \right) \right)
        \tag*{[$b_{j+1} = O(2^j\lg(dk))$]} \\
      & = O\left( \left( \dfrac{d}{2^j} + 1 \right)
        \left( 1 + \dfrac{2^j\lg(dk)}{\lambda} \right) \right)
        \tag*{[$t_j = \lfloor\sfrac{d}{2^j}\rfloor$]} \\
      & = O\left( \left( \dfrac{d}{2^j} + 1 \right)(1 + 2^j) \right)
        \tag*{[$\lg(dk) = O(\lambda)$]} \\
      & = O(d).
  \end{align*}
  By assumption, each product takes $O(d^\alpha)$ word operations. Packing and
  extracting the coefficients take $O(d)$ operations. The $O(\lg(2d))$
  reductions and the computation of $k^d$ therefore take $O(d^\alpha\lg d)$
  operations for divisor $d$. Since $\alpha > 1$,
  \begin{align*}
    \textstyle\sum_{d \mid n}d^\alpha
      & = \textstyle n^\alpha\sum_{j \mid n}j^{-\alpha} \\
      & \leq \textstyle n^\alpha\sum_{j \geq 1}j^{-\alpha} \\
      & = O(n^\alpha).
  \end{align*}
  The remaining steps fit this bound, and thus the total is\newline
  $O(n^\alpha\lg n)$ word operations.
\end{proof}

The analysis of \cref{cor:direct-unrank-time} gives
$O(n^{1+\alpha}\lg n\lg k)$ word operations for
\namedalg{\unrank{\Lyndon{n}{k}}}{alg:direct-unrank}. Karatsuba multiplication
gives
$\alpha = \lg 3$~\cite{Karatsuba:1962}; three-way Toom–Cook multiplication
gives $\alpha = \log_3 5$~\cite[\crefcustom{section}{1.3.3}]{Brent:2010}. For
space, we also
account for the workspace of the multiplication algorithm. For example,
Karatsuba multiplication of two $t$-word integers can use $O(t)$ extra
words~\cite[\crefcustom{section}{1.3.2}]{Brent:2010}.

\begin{theorem}
  \label{thm:power-multiplication-space}
  For $n,k \geq 2$, a length-$n$ prenecklace $\vy$ and $r \in[{L_{n,k}}]$, if
  multiplication of two $t$-word integers uses $O(t)$ extra words with a
  constant independent of the word size, then
  \namedalg{\rank{\Lyndon{n}{k}}}{alg:direct-rank} computes
  $\rank{\Lyndon{n}{k}}(\vy)$ and
  \namedalg{\unrank{\Lyndon{n}{k}}}{alg:direct-unrank} unranks $r$ using $O(n)$
  machine words each.
\end{theorem}
\begin{proof}
  As in the proof of \cref{thm:direct-space}, each packed operand for a divisor
  $d$ occupies $O(d)$ words. By assumption, each multiplication uses $O(d)$
  additional words. We reuse this workspace between products and divisors. The
  remaining variables, including $\mathsf P$, $\vy$, $\vu$, the Möbius
  values, $\mathcal D$, $Z$ and the ranks, occupy $O(n)$ words.
\end{proof}

\begin{remark}
  \label[remark]{rem:improvement-cost}
  The improvement in \cref{rem:linear-search} keeps the bounds of this section.
  At a position with $2m > n$ and $f < k$, the improved algorithm extracts the
  coefficient of $z^{n-m}$ in $S_{\mathsf P}(z)$, where $n - m < \sfrac{n}{2}$,
  within the time and space of a rank test. If
  $T_k - nr \geq (k - f)h$, the next symbol is $f$; otherwise the
  quotient $\lfloor\sfrac{(T_k - nr)}{h}\rfloor$ is below $k$ and fits
  in one machine word, so the division takes $O(n)$ word operations. At a
  position with $2m \leq n < 3m$, it makes at most two rank tests, and each
  step of the binary search evaluates the quadratic in $O(n)$ word operations.
  Thus every position makes $O(\lg k)$ rank tests and $O(n\lg k)$ further word
  operations, as in the proof of \cref{cor:direct-unrank-time}. The positions
  with $3m \leq n$ still make $O(\lg k)$ rank tests each, so the bounds stay
  the same.
\end{remark}

\section{Beyond Lyndon words}
\label{sec:periodweights}

The counts developed for Lyndon words also apply to other classes of words in
the literature~\cite{Kopparty:2016, Kociumaka:2016, Sawada:201703}. We rank and
unrank prenecklaces and necklaces, and the length-$n$ words in the order of
their positions in the lexicographically smallest de Bruijn sequence. We also
use the correspondence with Lyndon words to rank and unrank irreducible
polynomials. As in \cref{sec:complexity}, we state the time bounds in~the~\mbox{word-RAM}~model.

\subsection{Necklaces and related words}

The ranks for these classes follow from weighted sums of the counts $R_e(\vy)$
for a length-$n$ prenecklace $\vy$, which we obtain from coefficients of
$C_\vy(z)$ as in \cref{sec:ranking}. To unrank, we use the prefix search of
\namedalg{\unrank{\Lyndon{n}{k}}}{alg:direct-unrank} with a function
$W$ that is nondecreasing on length-$n$ prenecklaces, such as the
number of words of a class at most $\vy$. At position $m$, it selects the least
admissible symbol $\mathsf c$ with
$W(\mathsf P\mathsf c\,\mathsf k^{n-m}) \geq r$. As in
\cref{cor:direct-unrank-correctness}, it returns the least prenecklace $\vy$
with $W(\vy) \geq r$ after $O(n\lg k)$ evaluations of $W$.

\subsubsection{Prenecklaces}

We write
\[
  \Prenecklace{n}{k} =
  \{(\vu^{\lceil\sfrac{n}{e}\rceil})_{1:n}:e \in [n],
  \vu \in \Lyndon{e}{k}\}
\]
for the set of length-$n$ prenecklaces: by \cref{lem:admissible-extension},
each $\vy \in \Prenecklace{n}{k}$ arises from exactly one Lyndon word, namely
$\vy_{1:\lyn(\vy)}$. For $\vu \in \Lyndon{e}{k}$, the word
$(\vu^{\lceil\sfrac{n}{e}\rceil})_{1:n}$ is at most $\vy$ if and only if
$\vu \preccurlyeq_\lex \vy_{1:e}$. If $\vu \ne \vy_{1:e}$, the first $e$
symbols decide the comparison. Otherwise, by \cref{lem:overlap}, each
consecutive length-$e$ factor of $\vy$, and the shorter last factor,
is at least the prefix of $\vy$ of the same length. Thus
\[
  \rank{\Prenecklace{n}{k}}(\vy) = \sum_{e=1}^{n}R_e(\vy).
\]

\begin{corollary}
  \label[corollary]{cor:prenecklace-indexing}
  For $n,k \geq 2$, the words of $\Prenecklace{n}{k}$ can be ranked in
  $O(n^2\lg(nk)\lg n)$ word operations and unranked in
  $O(n^3\lg k\lg(nk)\lg n)$ word operations.
\end{corollary}
\begin{proof}
  For $e \in [n]$, \cref{thm:rank} applied to the prenecklace $\vy_{1:e}$ gives
  $eR_e(\vy)$ from the counts $N_d(\vy) = k^d - [z^d]C_\vy(z)$ with $d \mid e$.
  Unlike $\rank{\Lyndon{n}{k}}(\vy)$, the sum needs these counts for every
  $d \in [n]$. By the proof of \cref{thm:direct-time}, each extraction takes
  $O(d\lg(dk)\lg(2d))$ word operations, so all of them take
  $O(n^2\lg(nk)\lg n)$. Successive multiplications by $k$ give the powers $k^d$
  in $O(n^2)$ operations, and we sieve the Möbius values in $O(n\lg n)$. The
  divisor sums use $O(n\lg n)$ additions of integers occupying $O(n)$ words and
  $n$ divisions by single-word integers, taking $O(n^2\lg n)$ operations. This
  gives the ranking bound. The prefix search with
  $W = \rank{\Prenecklace{n}{k}}$ makes $O(n\lg k)$ evaluations,
  yielding the unranking bound.
\end{proof}

\subsubsection{Necklaces}

We write
$\Necklace{n}{k} = \{\vu^{\sfrac{n}{e}}:e \mid n,\vu \in \Lyndon{e}{k}\}$ for
the set of length-$n$ necklaces, each of which arises from exactly one Lyndon
word, its root. By \cref{cor:periodic-prefix}, $R_e(\vy)$ counts the necklaces
in $\Necklace{n}{k}$ with root length $e$ that are at most
$\vy \in \Prenecklace{n}{k}$, so
\[
  \rank{\Necklace{n}{k}}(\vy) = \sum_{e \mid n}R_e(\vy).
\]
We multiply by $n$, expand each $eR_e(\vy)$ by \cref{thm:rank} and
collect the coefficient of each $N_d(\vy)$. Since the Euler totient function
satisfies $\varphi(t) = \sum_{q \mid t}(\sfrac{t}{q})\mu(q)$, this gives the
formula of \citet[\crefcustom{section}{3}]{Sawada:201703},
\[
  n\rank{\Necklace{n}{k}}(\vy) = \sum_{d \mid n}
  \varphi\!\left( \dfrac{n}{d} \right)N_d(\vy).
\]

\begin{example}
  \label[example]{ex:necklace-rank}
  For $\vy = \mathsf{12123}$ in \cref{ex:counts}, $N_1(\vy) = 1$ and
  $N_5(\vy) = 101$. Since $\varphi(5) = 4$ and $\varphi(1) = 1$,
  \[
    5\rank{\Necklace{n}{k}}(\vy) = 4 \cdot 1 + 101.
  \]
  Thus the rank is $21$: these are the $20$ Lyndon words at most $\vy$ and the
  necklace $\mathsf 1^5$.
\end{example}

By \cref{thm:rank}, the sum $\sum_{d \in \mathcal D}\mu_dN_d(\vy)$
accumulated in step 4E of \namedalg{\rank{\Lyndon{n}{k}}}{alg:direct-rank}
equals $n\rank{\Lyndon{n}{k}}(\vy)$. With $\mathcal D = \divs{n}$
and the weight $\varphi(\sfrac{n}{d})$ in place of $\mu_d$, the same steps
compute $\rank{\Necklace{n}{k}}(\vy)$ by the formula above. We make the same
changes to \namedalg{\unrank{\Lyndon{n}{k}}}{alg:direct-unrank} and initialize
$Z = n|\Necklace{n}{k}|$. The proof of \cref{lem:fixed-divisor-counts} holds
for these weights, so step 6E2 computes
$T_c = n\rank{\Necklace{n}{k}}(\mathsf P\mathsf c\,\mathsf k^{n-m})$,
and the prefix search returns the necklace of rank $r$.

\begin{corollary}
  \label[corollary]{cor:necklace-indexing}
  For $n,k \geq 2$, we rank the words of $\Necklace{n}{k}$ in
  $O(n\lg(nk)\lg n\lg\lg n)$ word operations and unrank them in
  $O(n^2\lg k\lg(nk)\lg n)$ word operations.
\end{corollary}
\begin{proof}
  We compute the values $\varphi(\sfrac{n}{d})$ in $O(n\lg n)$ word operations
  by sieving multiples of each prime using the product formula for
  $\varphi$~\cite[\crefcustom{corollary}{5.6} and
    \crefcustom{section}{18.4}]{vonZurGathen:2013}. Each value fits
  in one word. By the proof of \cref{thm:direct-time}, each $N_d$ takes
  $O(d\lg(dk)\lg(2d))$ operations, and multiplying it by
  $\varphi(\sfrac{n}{d})$ takes $O(d)$. Since
  $\sum_{d \mid n}d = O(n\lg\lg n)$, this gives the ranking bound, and
  $\vy = \mathsf k^n$ gives $Z = n|\Necklace{n}{k}|$ in the same time. To
  unrank, each $\Nbar{d}$ is evaluated $O(d\lg k)$ times, plus once when its
  prefix is fixed, as in the proof of \cref{cor:direct-unrank-time}. Since
  $\sum_{d \mid n}d^2 = O(n^2)$, the stated~bound~follows.
\end{proof}

\subsubsection{De Bruijn sequences}

We write $\Granddaddy{n}{k}$ for the concatenation of the roots of the
necklaces in $\Necklace{n}{k}$, in lexicographic order. Read cyclically, it is
the lexicographically smallest de Bruijn sequence, also known as the
Granddaddy~\cite{Dragon:201808, Gabric:202603}: each word of $\Alphabet{n}{k}$
occurs in it exactly once as a factor~\cite{Fredricksen:1978}. We order
$\Alphabet{n}{k}$ by the starting positions of these occurrences, so the rank
of a word is its starting position.

\begin{example}
  \label[example]{ex:debruijn}
  For $k = 2$ and $n = 3$, the necklaces $\mathsf{111}$, $\mathsf{112}$,
  $\mathsf{122}$ and $\mathsf{222}$ have roots $\mathsf 1$, $\mathsf{112}$,
  $\mathsf{122}$ and $\mathsf 2$, so
  \[
    \Granddaddy{3}{2} = \mathsf 1\,\mathsf{112}\,\mathsf{122}\,\mathsf 2
    = \mathsf{11121222}.
  \]
  Read cyclically, its factors of length $3$ that start at positions
  $1,\ldots,8$ are the $8$ words of $\Alphabet{3}{2}$, each once. The first two
  necklaces have $1$ and $3$ distinct rotations, so $N_3(\mathsf{112}) = 4$.
  This is also the last position of the root $\mathsf{112}$, which occupies
  positions $2$ to $4$. The word $\mathsf{212}$ has rank $4$: it starts at the
  last symbol of the root $\mathsf{112}$ and continues into the root
  $\mathsf{122}$. The word $\mathsf{221}$ has rank $7$ and wraps around~to~position~$1$.
\end{example}

For $\vy \in \Prenecklace{n}{k}$, the proof of \cref{thm:rank} gives
\[
  N_n(\vy) = \sum_{e \mid n}eR_e(\vy),
\]
the cumulative length of the roots of the necklaces at most $\vy$, as in
\citet*{Kociumaka:2016}. If $\vy$ is a necklace with root $\vu$, then
$N_n(\vy)$ is the position of the last symbol of $\vu$ in $\Granddaddy{n}{k}$.
To unrank $r$, the prefix search with $W = N_n$ returns the least
prenecklace $\vy$ with $N_n(\vy) \geq r$. Since $N_n(\vy)$ depends only on the
necklaces at most $\vy$, this $\vy$ is a necklace with root $\vu$. The word
starts at index $r - N_n(\vy) + |\vu|$ of $\vu$, reading later roots as needed.

\begin{corollary}
  \label[corollary]{cor:debruijn-indexing}
  For $n,k \geq 2$, the words of $\Alphabet{n}{k}$ can be ranked in the order
  of $\Granddaddy{n}{k}$ in $O(n\lg(nk)\lg n)$ word operations and unranked in
  $O(n^2\lg k\lg(nk)\lg n)$ \mbox{word operations}.
\end{corollary}
\begin{proof}
  Given $\vw \in \Alphabet{n}{k}$, the filling-the-gap algorithm of
  \citet[\crefcustom{proposition}{32}]{Amram:202002} finds in $O(n)$ word
  operations a root $\vu$ and a word $\mathsf s$ such that $\vw\mathsf s$
  occurs in $\Granddaddy{n}{k}$, read cyclically, and ends at the last symbol
  of $\vu$.
  That symbol has position $N_n(\vu^{\sfrac{n}{|\vu|}})$, so $\vw$ has rank
  $1 + ((N_n(\vu^{\sfrac{n}{|\vu|}}) - |\mathsf s| - n) \bmod k^n)$. By the
  per-divisor analysis in the proof of \cref{thm:direct-time}, evaluating $N_n$
  takes $O(n\lg(nk)\lg n)$ word operations, which gives the ranking bound.

  To unrank, the prefix search makes $O(n\lg k)$ evaluations of
  $N_n$, and one more for the index in $\vu$. By
  \citet*[\crefcustom{claim}{34}]{Kociumaka:2016}, every word of
  $\Alphabet{n}{k}$ is a factor of at most four consecutive roots in
  $\Granddaddy{n}{k}$, read cyclically. We read the suffix of $\vu$
  from that index and complete the word with the next-root procedure of
  \citet[\crefcustom{proposition}{2}
    and~\crefcustom{proposition}{12}]{Amram:202002}
  in $O(n)$ more word~operations.
\end{proof}

For comparison, the necklace formula of \citet{Sawada:201703} uses the counts
$N_d$, and the method of \citet*[\crefcustom{lemma}{6}
  and~\crefcustom{lemma}{15}]{Kociumaka:2016} computes each
$N_d$ in $O(d^2\lg k)$ word operations. Summing over divisors gives
$O(n^2\lg k)$ for ranking necklaces and, by repeated ranking, $O(n^3\lg^2 k)$
for unranking them. \citet*[\crefcustom{theorem}{33}
  and~\crefcustom{theorem}{36}]{Kociumaka:2016} also rank in the
order of $\Granddaddy{n}{k}$ in $O(n^2\lg k)$ word operations and find the
symbol at a given position in $O(n^3\lg^2 k)$. For fixed $k$,
\cref{cor:necklace-indexing,cor:debruijn-indexing} improve the ranking bounds
from quadratic to nearly linear and the unranking bounds from cubic to nearly
quadratic in $n$.

\subsection{Ranking and unranking irreducible polynomials}
\label{sec:polynomials}

We let $q = p^a$, where $p$ is prime and $a \geq 1$, and write $\Irred{q}{n}$
for the set of monic irreducible polynomials of degree $n \geq 2$ over
$\Field{q}$, with cardinality $I_q(n) = |\Irred{q}{n}|$. We consider the field
tower $\Field{p} \subseteq \Field{q} \subseteq \Field{q^n}$, with
$\Field{q} \mathrel{\cong} \Field{p}[Y]/(g)$ and
$\Field{q^n} \mathrel{\cong} \Field{q}[X]/(F)$, where $g$ and $F$ are
irreducible polynomials of degrees $a$ and $n$, respectively.

We use the polynomial basis $\alpha = (1,y,\ldots,y^{a-1})$ of $\Field{q}$ over
$\Field{p}$, where $y$ is the residue class of $Y$, to represent elements of
$\Field{q}$ by base-$p$ digits. For $v \in \Field{q}$, let
$(v_0,\ldots,v_{a-1}) \in \Field{a}{p}$ be its coefficients in the basis
$\alpha$ over $\Field{p}$. We identify each element of $\Field{p}$ with its
representative in $\{0,\ldots,p - 1\}$. For $r \in [q]$, we set
\begin{align*}
  \rank{\Field{q}}(v) & = 1 + \sum_{j=0}^{a-1}v_jp^j, \\
  \unrank{\Field{q}}(r) & = \sum_{j=0}^{a-1}
  \left( \left\lfloor \dfrac{r - 1}{p^j} \right\rfloor \bmod p \right)y^j.
\end{align*}
We also use a normal basis $\beta = (\beta_1,\ldots,\beta_n)$, with
$\beta_i = \beta_1^{q^{i-1}}$, of $\Field{q^n}$ over $\Field{q}$ to
represent elements of $\Field{q^n}$ by their coordinates in $\Field{n}{q}$.
Raising an element to the $q$-th power rotates these coordinates.
The words of $\Lyndon{n}{q}$ are in one-to-one correspondence with the
polynomials in $\Irred{q}{n}$~\cite{Bshouty:201602, Fripertinger:1999}, so
$L_{n,q} = I_q(n)$.

\begin{theorem}[{\cite[\crefcustom{section}{6}]{Reutenauer:1988}}]
  \label{thm:normal-basis-correspondence}
  For each $\vu \in \Lyndon{n}{q}$, let $z_i = \unrank{\Field{q}}(u_i)$ for
  $i \in [n]$, let $z$ be the element of $\Field{q^n}$ with normal-basis
  coordinates $(z_1,\ldots,z_n)$, and let $P$ be the minimal polynomial of $z$
  over $\Field{q}$. The composition of the maps
  \[
    \begin{array}{ccccccc}
      \Lyndon{n}{q} & \longrightarrow &      \Field{n}{q} & \longrightarrow &
        \Field{q^n}
        & \longrightarrow & \Field{q}[X] \\
            \vu &   \longmapsto   & (z_1,\ldots,z_n) &   \longmapsto   &    z
              &   \longmapsto   &    P
    \end{array}
  \]
  is a bijection from $\Lyndon{n}{q}$ onto $\Irred{q}{n}$.
\end{theorem}

We now discuss how to compute the bijection of
\cref{thm:normal-basis-correspondence}. The $n$ rotations of a Lyndon word
$\vu$ are distinct, so the corresponding element $z$ has $n$ distinct
conjugates. These are the roots of $P$, giving
$P = \prod_{i=0}^{n-1}(X - z^{q^i})$. To reverse the construction, we take any
root of $P$ in $\Field{q^n}$, convert its normal-basis coordinates to symbols
and select the least rotation of the resulting word. We use the basis $\alpha$
to order $\Field{q}$ and associate each alphabet symbol with a field element.
Together with $\beta$, this association determines the polynomial corresponding
to each Lyndon word. The rank of each polynomial is the position of its Lyndon
word in lexicographic~order.

Given $P \in \Irred{q}{n}$,
\namedalg{\rank{\Irred{q}{n}}}{alg:polynomial-rank}
recovers its rank; given $r \in[I_q(n)]$,
\namedalg{\unrank{\Irred{q}{n}}}{alg:polynomial-unrank}
returns the polynomial at rank $r$. The inputs $p$, $g$ and $F$ represent
$\Field{q^n}$, and $\beta_1$ specifies $\beta$ by successive $q$-th
powers. The field representation determines $a = \deg g$, $q = p^a$,
$n = \deg F$ and the basis $\alpha$. We write
$\operatorname{coord}(p,g,F,\beta_1,z)$ for the normal-basis coordinates of
$z \in \Field{q^n}$, and $\operatorname{root}(p,g,F,\beta_1,P)$ for a procedure
that returns a root of $P$ in $\Field{q^n}$.

\begin{algorithm}[tbp]
  \small
  \setlist[algsteps]{nolistsep,leftmargin=1.7em,labelsep=.25em}
  \stepcounter{algorithm}
  \noindent\begin{minipage}[t]{.49\textwidth}
    \raggedright
    \begin{subalgbox}{$\rank{\Irred{q}{n}}(p,g,F,\beta_1,P;r)$}
      \label{alg:polynomial-rank}
      \begin{algsteps}
        \item Set
          $z \gets \operatorname{root}(p,g,F,\beta_1,P)$.
        \item Set
          $(z_1,\ldots,z_n) \gets \operatorname{coord}(p,g,F,\beta_1,z)$.
        \item For $i = 1,\ldots,n$, set
          $w_i \gets \rank{\Field{q}}(z_i)$.
        \item Set $\vw \gets \vw_1\cdots\vw_n$.
        \item Set
          $\vu \gets \rot{\vw}$.
        \item Set $r \gets \rank{\Lyndon{n}{q}}(n,q,\vu)$.
        \item Return $r$.
      \end{algsteps}
    \end{subalgbox}
  \end{minipage}
  \hfill\begin{minipage}[t]{.49\textwidth}
    \raggedright
    \begin{subalgbox}{$\unrank{\Irred{q}{n}}(p,g,F,\beta_1,r;P)$}
      \label{alg:polynomial-unrank}
      \begin{algsteps}
        \item Set $\vu \gets \unrank{\Lyndon{n}{q}}(n,q,r)$.
        \item For
          $i = 1,\ldots,n$, set
          $z_i \gets \unrank{\Field{q}}(u_i)$.
        \item Set
          $z \gets \sum_{i=1}^n z_i\beta_i$.
        \item Set
          $P \gets \prod_{i=0}^{n-1}(X - z^{q^i})$.
        \item Return $P$.
      \end{algsteps}
    \end{subalgbox}
  \end{minipage}
  \addtocounter{algorithm}{-1}
  \caption{Ranking and unranking irreducible polynomials.}
  \label{alg:polynomial-indexing}
\end{algorithm}

\begin{example}
  \label[example]{ex:polynomials}
  Take $p = q = 2$, $g = Y$ and $F = X^3 + X^2 + 1$, so that $a = 1$, $n = 3$
  and $\rank{\Field{2}}(v) = 1 + v$. In $\Field{8} \cong \Field{2}[X]/(F)$, let
  $\beta_1$ be the residue class of $X$; then
  $\beta = (\beta_1,\beta_1^2,\beta_1^4)$ is a normal basis of $\Field{8}$ over
  $\Field{2}$. The Lyndon words $\mathsf{112}$ and $\mathsf{122}$ of
  $\Lyndon{3}{2}$ give
  \begin{align*}
    \mathsf{112} & \longmapsto (0,0,1) \longmapsto \beta_1^4
      \longmapsto X^3 + X^2 + 1, \\
    \mathsf{122} & \longmapsto (0,1,1) \longmapsto \beta_1^2 + \beta_1^4
      \longmapsto X^3 + X + 1.
  \end{align*}
  These polynomials have ranks $1$ and $2$ in $\Irred{2}{3}$, respectively. To
  rank $X^3 + X + 1$,
  \namedalg{\rank{\Irred{q}{n}}}{alg:polynomial-rank}
  may find its root $\beta_1 + \beta_1^4$, whose coordinates give the word
  $\mathsf{212}$. Its least rotation is $\mathsf{122}$, so the rank is $2$.
\end{example}

The following result shows that the algorithms implement
\cref{thm:normal-basis-correspondence} and that the rank is independent of the
root.
\begin{lemma}
  \label[lemma]{lem:normal-basis}
  Let $P \in \Irred{q}{n}$ and let $\beta$ be a normal basis of $\Field{q^n}$
  over $\Field{q}$. For any choice of root of $P$ in $\Field{q^n}$,
  \[
    \unrank{\Irred{q}{n}}\!\bigl( p,g,F,\beta_1,
    \rank{\Irred{q}{n}}(p,g,F,\beta_1,P) \bigr) = P.
  \]
\end{lemma}
\begin{proof}
  Let $z$ be any root of $P$ in $\Field{q^n}$ and $\vu$ the least rotation of
  its decoded word. Since $P$ is irreducible of degree $n$ over $\Field{q}$,
  the conjugates $z,z^q,\ldots,z^{q^{n-1}}$ are distinct. Raising an element of
  $\Field{q^n}$ to the $q$-th power rotates its normal-basis coordinates, since
  the $q$-th power fixes the coefficients in $\Field{q}$ and
  $\beta_1^{q^n} = \beta_1$. Distinct elements have distinct coordinates, so
  these conjugates give $n$ distinct rotations of the word decoded from $z$.
  Thus $\vu$ is a Lyndon word.

  Its corresponding element is $z' = z^{q^t}$ for some $0 \leq t < n$. Ranking
  $P$ gives $\rank{\Lyndon{n}{q}}(n,q,\vu)$, and unranking this rank recovers
  $\vu$ by \cref{cor:direct-unrank-correctness}. Since
  $(z')^{q^i} = z^{q^{t+i}}$ and $z^{q^n} = z$, the shift
  $i \mapsto (t + i)\bmod n$ permutes the factors. Therefore,
  \begin{align*}
    \unrank{\Irred{q}{n}}\!\bigl(p,g,F,\beta_1,
      \rank{\Irred{q}{n}}(p,g,F,\beta_1,P)\bigr)
      & = \textstyle\prod_{i=0}^{n-1}(X - (z')^{q^i}) \\
      & = \textstyle\prod_{i=0}^{n-1}(X - z^{q^i}) \\
      & = P.
  \end{align*}
  Thus the claim holds.
\end{proof}
To compute $\operatorname{coord}$, we form a matrix $C$ whose $i$-th column
contains the polynomial-basis coordinates of $\beta_i$ in $\Field{q^n}$; the
normal-basis coordinates of an element with coefficient column $b$ are
$C^{-1}b$. We use the word-RAM model of \cref{def:word-ram} with $k = q$ and
assume independent random bits can be drawn in constant time. With the
polynomial basis above, each operation in $\Field{q}$, including inversion,
takes $O(a^2 + \lg q)$ word operations. Indeed, classical polynomial arithmetic
uses $O(a^2)$ operations in $\Field{p}$ and $O(a)$ inversions in
$\Field{p}$~\cite[\crefcustom{theorem}{3.11}]{vonZurGathen:2013}. Each
inversion takes $O(\lg p)$ word operations by the Euclidean
algorithm~\cite[\crefcustom{section}{3.3}]{vonZurGathen:2013}. Arithmetic in
$\Field{q^n}$ takes $O(n^2)$ operations in $\Field{q}$.

Given $p,g,F,\beta_1$, we form $C$ by taking $n - 1$ successive
$q$-th powers of $\beta_1$ and invert it by elimination. This takes
$O(n^3\lg q(a^2 + \lg q))$ word operations. We include this cost in the bounds
below and reuse both matrices for subsequent queries. If a normal generator is
needed, it can be constructed beforehand~\cite{Giesbrecht:202609}.

\begin{proposition}
  \label[proposition]{prop:polynomial-ranking-time}
  For every $P \in \Irred{q}{n}$,
  \namedalg{\rank{\Irred{q}{n}}}{alg:polynomial-rank}
  takes $O(n^5\lg q(a^2 + \lg q))$ expected word operations.
\end{proposition}
\begin{proof}
  Over $\Field{q^n}$, the polynomial $P$ splits into $n$ distinct linear
  factors. Randomized equal-degree factorization finds them using $O(n^3\lg q)$
  expected operations in $\Field{q^n}$~\cite[\crefcustom{theorem}{20.7}
    and~\crefcustom{theorem}{20.8}]{Shoup:2009}. We
  draw at most $n$ random polynomial coefficients in $\Field{q^n}$ per stage,
  with $O(\lg n)$ stages in expectation. We draw a uniform element of
  $\Field{q^n}$ by unranking $n$ independent uniform ranks in $[q]$ in the
  polynomial basis of $\Field{q}$ and using them as coefficients. This takes
  $O(n\lg q)$ word operations in expectation. The random choices take
  $O(n^2\lg n\lg q)$ expected word operations. Each operation in $\Field{q^n}$
  takes $O(n^2(a^2 + \lg q))$ word operations, so finding a root takes
  $O(n^5\lg q(a^2 + \lg q))$~in~expectation.

  Forming and inverting $C$ takes $O(n^3\lg q(a^2 + \lg q))$ word operations,
  and applying $C^{-1}$ takes $O(n^2(a^2 + \lg q))$. Converting the coordinates
  to symbols takes $O(na)$ word operations in the polynomial basis. Comparing
  all rotations takes $O(n^2)$ word operations. Finally, ranking the resulting
  Lyndon word takes $O(n\lg(nq)\lg n\lg\lg n)$ word operations by
  \cref{thm:direct-time}.
\end{proof}

\begin{remark}
  \namedalg{\rank{\Irred{q}{n}}}{alg:polynomial-rank}
  can also be implemented deterministically in time polynomial in $n$ and
  $\lg q$. An $\Field{q}$-isomorphism from $\Field{q}[T]/(P)$ to $\Field{q^n}$
  maps the residue class of $T$ to a root of $P$. The multiplication tables of
  both fields follow from $P$ and $F$, and Lenstra's algorithm finds an
  isomorphism in polynomial
  time~\cite[\crefcustom{theorem}{9.3}]{Lenstra:1991}.
\end{remark}

\begin{proposition}
  \label[proposition]{prop:polynomial-unranking-time}
  For every $r \in [I_q(n)]$,
  \namedalg{\unrank{\Irred{q}{n}}}{alg:polynomial-unrank}
  takes $O(n^3\lg q(a^2 + \lg q))$ word operations.
\end{proposition}
\begin{proof}
  By \cref{cor:direct-unrank-time}, unranking the Lyndon word takes
  $O(n^2\lg q\lg(nq)\lg n)$ word operations. Converting its symbols and
  applying $C$ take
  $O(na + n^2(a^2 + \lg q))$ word operations. The product in step 4 is
  the minimal polynomial of $z$, which has degree $n$, so we compute it by
  expressing $z^n$ in the basis $1,z,\ldots,z^{n-1}$. Computing these powers
  and solving the resulting system by Gaussian elimination take $O(n^3)$
  operations in
  $\Field{q}$~\cite[\crefcustom{section}{12.3}]{vonZurGathen:2013}. Since
  $(\lg n)^2 = O(n)$ and $\lg q \geq 1$, the Lyndon unranking cost is
  $O(n^3(\lg q)^2)$. Together with preprocessing, these costs yield~the~claim.
\end{proof}

\citet*{Cattell:200011} generate irreducibles over $\Field{2}$, and
\citet*{Bshouty:201602} enumerate them over $\Field{q}$ using Lyndon words. To
the best of our knowledge, this combination of the normal-basis correspondence
and Lyndon ranking has not previously been used to rank and unrank irreducible
polynomials without discrete logarithms. The inverse of the multiplicative
correspondence of \citet{Golomb:1969}, by contrast, recovers an exponent by a
discrete logarithm~\cite{Kopparty:2016}.

\section{Experiments}
\label{sec:experiments}

\begin{figure}[tbp]
  \centering
  \resizebox{\linewidth}{!}{\setlength{\unitlength}{0.0500bp}\begin{picture}(8260.00,2000.00)\color{black}\put(465,121){\makebox(0,0)[r]{\strut{}2}}\put(465,809){\makebox(0,0)[r]{\strut{}64}}\put(465,1520){\makebox(0,0)[r]{\strut{}128}}\put(2165,121){\makebox(0,0)[r]{\strut{}}}\put(2165,809){\makebox(0,0)[r]{\strut{}}}\put(2165,1520){\makebox(0,0)[r]{\strut{}}}\put(3864,121){\makebox(0,0)[r]{\strut{}}}\put(3864,809){\makebox(0,0)[r]{\strut{}}}\put(3864,1520){\makebox(0,0)[r]{\strut{}}}\put(5564,121){\makebox(0,0)[r]{\strut{}}}\put(5564,809){\makebox(0,0)[r]{\strut{}}}\put(5564,1520){\makebox(0,0)[r]{\strut{}}}\put(0,0){\includegraphics[width={413.00bp},height={100.00bp}]{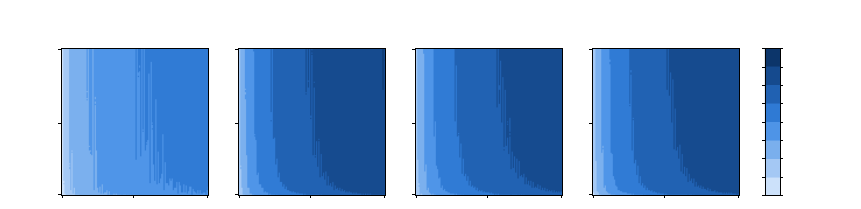}}\put(85,820){\rotatebox{-270.00}{\makebox(0,0){\strut{}$k$}}}\put(1282,1778){\makebox(0,0){\strut{}$\mathrm{unrank}_{\mathcal{L}_{n,k}}$}}\put(2104,820){\rotatebox{-270.00}{\makebox(0,0){\strut{}}}}\put(2981,1778){\makebox(0,0){\strut{}KRR (dynamic)}}\put(3803,820){\rotatebox{-270.00}{\makebox(0,0){\strut{}}}}\put(4681,1778){\makebox(0,0){\strut{}KRR (series)}}\put(5503,820){\rotatebox{-270.00}{\makebox(0,0){\strut{}}}}\put(7593,116){\makebox(0,0)[l]{\strut{}$10^{-7}$}}\put(7593,292){\makebox(0,0)[l]{\strut{}$10^{-6}$}}\put(7593,468){\makebox(0,0)[l]{\strut{}$10^{-5}$}}\put(7593,644){\makebox(0,0)[l]{\strut{}$10^{-4}$}}\put(7593,820){\makebox(0,0)[l]{\strut{}$10^{-3}$}}\put(7593,996){\makebox(0,0)[l]{\strut{}$10^{-2}$}}\put(7593,1173){\makebox(0,0)[l]{\strut{}$10^{-1}$}}\put(7593,1349){\makebox(0,0)[l]{\strut{}$10^0$}}\put(7593,1525){\makebox(0,0)[l]{\strut{}$10^1$}}\put(8122,820){\rotatebox{-270.00}{\makebox(0,0){\strut{}Median time (s)}}}\put(6380,1778){\makebox(0,0){\strut{}SW}}\end{picture}}
  \par
  \resizebox{\linewidth}{!}{\setlength{\unitlength}{0.0500bp}\begin{picture}(8260.00,2000.00)\color{black}\put(465,497){\makebox(0,0)[r]{\strut{}2}}\put(465,1185){\makebox(0,0)[r]{\strut{}64}}\put(465,1896){\makebox(0,0)[r]{\strut{}128}}\put(582,313){\makebox(0,0){\strut{}2}}\put(1271,313){\makebox(0,0){\strut{}64}}\put(1982,313){\makebox(0,0){\strut{}128}}\put(2165,497){\makebox(0,0)[r]{\strut{}}}\put(2165,1185){\makebox(0,0)[r]{\strut{}}}\put(2165,1896){\makebox(0,0)[r]{\strut{}}}\put(2281,313){\makebox(0,0){\strut{}2}}\put(2970,313){\makebox(0,0){\strut{}64}}\put(3681,313){\makebox(0,0){\strut{}128}}\put(3864,497){\makebox(0,0)[r]{\strut{}}}\put(3864,1185){\makebox(0,0)[r]{\strut{}}}\put(3864,1896){\makebox(0,0)[r]{\strut{}}}\put(3981,313){\makebox(0,0){\strut{}2}}\put(4670,313){\makebox(0,0){\strut{}64}}\put(5381,313){\makebox(0,0){\strut{}128}}\put(5564,497){\makebox(0,0)[r]{\strut{}}}\put(5564,1185){\makebox(0,0)[r]{\strut{}}}\put(5564,1896){\makebox(0,0)[r]{\strut{}}}\put(5680,313){\makebox(0,0){\strut{}2}}\put(6369,313){\makebox(0,0){\strut{}64}}\put(7080,313){\makebox(0,0){\strut{}128}}\put(0,0){\includegraphics[width={413.00bp},height={100.00bp}]{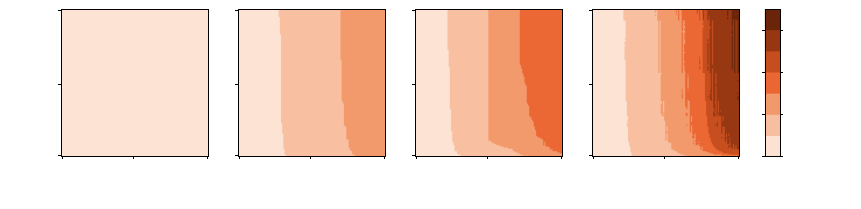}}\put(85,1196){\rotatebox{-270.00}{\makebox(0,0){\strut{}$k$}}}\put(1282,124){\makebox(0,0){\strut{}$n$}}\put(1282,1901){\makebox(0,0){\strut{}}}\put(2104,1196){\rotatebox{-270.00}{\makebox(0,0){\strut{}}}}\put(2981,124){\makebox(0,0){\strut{}$n$}}\put(3803,1196){\rotatebox{-270.00}{\makebox(0,0){\strut{}}}}\put(4681,124){\makebox(0,0){\strut{}$n$}}\put(5503,1196){\rotatebox{-270.00}{\makebox(0,0){\strut{}}}}\put(6380,124){\makebox(0,0){\strut{}$n$}}\put(7593,492){\makebox(0,0)[l]{\strut{}128}}\put(7593,894){\makebox(0,0)[l]{\strut{}256}}\put(7593,1297){\makebox(0,0)[l]{\strut{}512}}\put(7593,1700){\makebox(0,0)[l]{\strut{}1024}}\put(8122,1196){\rotatebox{-270.00}{\makebox(0,0){\strut{}Peak heap (KiB)}}}\end{picture}}
  \par
  \caption{
    Median unranking time (top) and peak tracked heap (bottom) for
    $2 \leq n,k \leq 128$, with $37$ ranks per cell and a shared
    logarithmic scale in each~row.
  }
  \label{fig:full-unranking}
\end{figure}

We compare four unranking methods with respect to running time and peak heap
usage. Our implementation follows
\namedalg{\unrank{\Lyndon{n}{k}}}{alg:direct-unrank} with the
improvement in \cref{rem:linear-search}. Two of the other methods
repeatedly rank candidates using the automaton path-counting algorithms of
\citet*{Kociumaka:2016}: sparse dynamic programming
(\textsf{KRR (dynamic)};~\cite[\crefcustom{lemma}{25}]{Kociumaka:2016})
and power-series inversion
(\textsf{KRR (series)};~\cite[\crefcustom{section}{6}]{Kociumaka:2016}). The
fourth method is an adaptation of the Sawada–Williams unranking algorithm
(\textsf{SW})~\cite[\crefcustom{section}{4}]{Sawada:201703}.

\subsection{Implementation details}

We implement the four methods in C, using
the Fast Library for Number Theory (FLINT)~\cite{FLINT:202606} for
exact integer and polynomial arithmetic. Each method reuses its workspace
across queries. For truncated polynomial products, FLINT chooses among several
multiplication algorithms according to the operands and its configuration. Thus
our implementation does not force the multiplication algorithms used to
establish the word-RAM bounds. It also computes the even and odd sections
needed by \cref{prop:coefficient-reduction} directly, without forming both full
products.

\subsection{Test machine and parameters}

We provide the implementations and benchmark driver in
\code{orb}~\cite{Zambonin:2026}. We ran the experiments on an AMD Ryzen AI
Max+ 395 under GNU/Linux kernel 7.3.6, using
the GNU Compiler Collection (GCC) 16.2.1 with
\code{-O3 -march=native}, FLINT 3.6.0 and
the GNU Multiple Precision Arithmetic Library (GMP) 6.3.0. For timing,
we ran jobs on isolated cores, used the performance governor, and disabled
simultaneous multithreading, frequency boost and address space layout
randomization. For every $n,k \in \{2,\ldots,128\}$, we generated 32
random ranks with seed $42$, together with the first and last ranks and three
ranks near the quartiles. All methods produced the same words. We warmed up
each method and measured elapsed time with \code{CLOCK\_MONOTONIC}. A
preliminary timing selected a common number of repetitions for
these $37$ ranks, between $1$ and $10^4$, targeting a $1$ ms batch. We
excluded setup and verification from the timed region. We report the median,
over the $37$ ranks, of the average time per call in each
batch~(\cref{fig:full-unranking}).

\subsection{Running time}

In \cref{fig:full-unranking}, our method has a lower median time than
\textsf{KRR (dynamic)}, \textsf{KRR (series)} and \textsf{SW} in all $16\,129$
parameter pairs. The smallest speedup occurs at $(n,k) = (2,2)$, where our
method takes $119$ ns and \textsf{SW} takes $169$ ns. At $(n,k) = (128,128)$,
it takes $2.6$ ms, compared with $1\,021.9$ ms for \textsf{KRR (dynamic)},
$585.5$ ms for \textsf{KRR (series)} and $945.8$ ms for \textsf{SW},
corresponding to speedups of approximately $392$, $225$ and $363$ times,
respectively.

Increasing the alphabet size affects both the candidate search and the size of
the integers in the counts. For instance, at $n = 128$, the median time of our
method increases from $0.40$ ms for $k = 2$ to $2.6$ ms for $k = 128$. The
variation with $n$ is not monotone: at $k = 128$, the same method takes $3.2$,
$4.6$ and $3.3$ ms for $n = 119$, $120$ and $121$, respectively. This variation
is consistent with the divisor sum in \cref{cor:direct-rank}: its nonzero
Möbius terms depend on the factorization of $n$, although operand sizes also
affect timings.

\subsection{Memory}

We measure the peak live FLINT and GMP heap payload using allocation hooks.
This count includes workspace construction, warmup, queries and a common
baseline, but excludes the stack, allocator metadata and allocations outside
these hooks. The peak of our implementation is lower than that of each
comparator in every tested cell. At $(n,k) = (128,128)$, it uses $173$ KiB,
compared with $351$, $488$ and $1\,143$ KiB for \textsf{KRR (dynamic)},
\textsf{KRR (series)} and \textsf{SW}, respectively. The common baseline is
approximately $164$ KiB, so differences are small for the shortest words. For
$n = 128$, the peak of \textsf{SW} rises from $382$ KiB at $k = 2$ to $1\,143$
KiB at $k = 128$. For longer words, the coefficient arrays of our
implementation avoid the square tables used by the other implementations.

\FloatBarrier
\section{Conclusion}
\label{sec:conclusion}

We have given a ranking algorithm for Lyndon words based on coefficient
extraction and an unranking algorithm based on repeated ranking. Counting the
words whose rotations all exceed a prenecklace, instead of those with a
rotation at most it, reduces each rank to one coefficient of a rational
function per divisor of the length. For a fixed alphabet, the unranking
algorithm has a subcubic word-RAM bound. On our test grid, our implementation
is faster than the compared methods and uses less tracked heap throughout.
The same counts also rank and unrank prenecklaces and necklaces, and
index the lexicographically smallest de Bruijn sequence. A normal-basis
correspondence orders irreducible polynomials for indexing without~discrete~logarithms.

\citet{Gabric:202607} ask how to rank and unrank necklaces efficiently in
colexicographic order. In this order, we compare necklaces from right to left.
Concatenating their roots in that order gives the $k$-ary Grandmama de Bruijn
sequence of \citet*{Dragon:201808}. Extending our counts to that order could
index this sequence in the same way, but colexicographic counting and
factors crossing root boundaries require further work.

\subsection*{Acknowledgment}

G. Zambonin was partially supported by the Fundação de Amparo à
Pesquisa e Inovação do Estado de Santa Catarina (FAPESC), Edital 62/2024,
and by the National Operator of the Civil Registry of Natural Persons (ON-RCPN)
of Brazil. L. Moura and D. Panario were partially supported by the Natural
Sciences and Engineering Research Council of Canada (NSERC) through grants
RGPIN-2023-03890 and RGPIN-2024-05341, respectively.

During the preparation of this work, the first author used
Claude Opus 5.5 (Anthropic) and GPT 6.1 Terra (OpenAI) for language editing
and help with parts of the accompanying code. The first author
reviewed and edited the output as needed, and the authors take full
responsibility for the content of the~publication.

\bibliographystyle{unsrtnat}
\bibliography{references}

\end{document}